\documentclass[11pt]{article}
\usepackage{amssymb,amsmath,mathrsfs,amsthm,indentfirst,graphicx,float,epstopdf} % font used for R in Real numbers
\newtheorem{Definition}{Definition}[section]
\usepackage[numbers,sort&compress]{natbib}
\usepackage[colorlinks=true]{hyperref}
\hypersetup{urlcolor=blue, citecolor=red}

\begin{document}

\title{\bf Global existence and boundedness of weak solutions to a 2D self-consistent chemotaxis-Navier-Stokes system with nonlinear diffusion}
	
\author{Qiyang Wang$^1$, Huijuan Song$^1$\thanks{Corresponding author. E-mail: {\it songhj@jxnu.edu.cn}.}, Jiashan Zheng$^2$
\\
{\small $^1$\it School of Mathematics and Statistics, Jiangxi Normal University, Nanchang 330022, China}
\\
{\small $^2$\it School of Mathematics and Information Sciences, Yantai University, Yantai 264005, China}
}

\date{}

\maketitle

\begin{abstract}
In this paper, we consider an initial-boundary value problem for the self-consistent chemotaxis-Navier-Stokes system with nonlinear diffusion
\begin{equation*}
\begin{cases}
n_t+u\cdot \nabla n=\Delta n^m-\nabla \cdot ( n \nabla c ) +\nabla \cdot ( n\nabla \phi ), &x\in \Omega ,~t>0,\\
c_t+u\cdot \nabla c=\Delta c-c+n,& x\in \Omega ,~t>0,\\
u_t+\kappa ( u\cdot \nabla ) u+\nabla P=\Delta u-n\nabla \phi +n\nabla c,&	 x\in \Omega ,~t>0,\\
\nabla \cdot u=0,& x\in \Omega ,~t>0,\\
\end{cases}
\end{equation*}
where $\Omega \subset \mathbb{R}^2$ is a bounded domain with smooth boundary, $\kappa\in \mathbb{R}$ and $\phi\in W^{2,\infty}(\Omega)$. We prove that, if $m>\frac32$, then under no-flux boundary conditions for $n, c$ and homogeneous Dirichlet boundary condition for $u$, the system admits at least one globally bounded weak solution for any reasonably regular initial data.
\\
{2020MSC:} 35K55, 35Q92, 35Q35, 92C17
\end{abstract}
	
\let\oldsection\section
\def\SEC{\oldsection}
\renewcommand\section{\setcounter{equation}{0}\SEC}
\renewcommand\thesection{\arabic{section}}
\renewcommand\theequation{\thesection.\arabic{equation}}
\newtheorem{proposition}{Proposition}[section]
\newtheorem{definition}{Definition}[section]
\newtheorem{lemma}{Lemma}[section]
\newtheorem{theorem}{Theorem}[section]
\newtheorem{remark}{Remark}[section]
\newtheorem{corollary}{Corollary}[section]
\def\pd#1#2{\dfrac{\partial#1}{\partial#2}}
\allowdisplaybreaks
\renewcommand{\proofname}{\indent\it\bfseries Proof}

\section{Introduction}\label{1.1}

%{\bf Chemotaxis-fluid model with production of chemoattractant.}
To describe the motion of swimming bacteria under the combined effects of diffusion, oxygen-taxis and transport through an incompressible fluid, while also accounting for signal production, several studies have extended the classical Keller-Segel model to the following chemotaxis-Navier-Stokes system:
\begin{equation}\label{pl}
\begin{cases}
		n_t+u\cdot \nabla n=\Delta n-\nabla \cdot( n(1+n)^{-\alpha}\nabla c)  ,&x\in \Omega ,~t>0,\\
		c_t+u\cdot \nabla c=\Delta c-c+n,&x\in \Omega ,~t>0,\\
		u_t+\kappa( u\cdot \nabla) u+\nabla P=\Delta u+n\nabla \phi ,&x\in \Omega ,~t>0,\\
		\nabla \cdot u=0 ,& x\in \Omega ,~t>0
\end{cases}
\end{equation}
subject to homogeneous boundary conditions of Neumann type for $n$ and $c$, and of Dirichlet type for $u$, in a bounded domain $\Omega\subset\mathbb{R}^N$ ($N=2$, $3$) with smooth boundary, where $n$, $c$, $u$ and $P$ denote the cell density, the oxygen concentration, the fluid velocity field and the associated pressure, respectively, $\alpha\ge0$, $\phi$ is a given potential function and $\kappa\in\mathbb{R}$ represents the strength of nonlinear fluid convection. In the two-dimensional case, for $\alpha>0$, Wang, Winkler and Xiang \cite{Y-M-Z(18)} proved that for all suitably regular initial data, the initial-boundary
value problem possesses a globally defined bounded classical solution in bounded convex domains. The simplified version where $\kappa=0$ was studied in \cite{WX(15)}. While for $\alpha=0$, Winkler \cite{M(20)} established the existence of a global generalized solution provided that the initial component $n_0$ satisfies $\int_{\Omega}n_0<2\pi$; moreover, if $\int_{\Omega}n_0<m_*$ for some $m_*<2\pi$, then there exists $T>0$ such that the generalized solution solves the problem in the classical sense in $\Omega\times(T,\infty)$. On the other hand, in the three-dimensional case, Liu and Wang \cite{LW(17)} obtained the existence of global weak solutions for $\alpha\ge\frac37$; later, Wang \cite{Wang(17)} proved the existence of global very weak solutions for $\alpha>\frac13$, a result that was subsequently improved by Ke and Zheng \cite{Y-J(19)} to weak solutions for the same $\alpha$ range. Additionally, the existence and boundedness
of global classical solutions was established first in \cite{WX(16)} for $\alpha>\frac12$ and then in \cite{W(18)} for $\alpha>\frac13$ provided that $\kappa=0$. There have also been fruitful results on the corresponding signal-consumption model where the second equation in \eqref{pl} is replaced by $c_t+u\cdot\nabla c=\Delta c-nc$, originally proposed by Tuval et al. \cite{I(05)}; see, for example, \cite{W(12),JWZ-15,W(14),W(16),W(17),WC(15),ZL(15)}.

Apart from the model \eqref{pl} itself, several variants have been widely investigated. In particular,
to capture the finite-size effect of bacteria by assuming density-dependent random cell movement, the chemotaxis-Navier-Stokes system with porous medium-type diffusion has been considered:
\begin{equation}\label{sys2}
\begin{cases}
		n_t+u\cdot \nabla n=\Delta n^m-\nabla \cdot( n(1+n)^{-\alpha}\nabla c)  ,&x\in \Omega ,~t>0,\\
		c_t+u\cdot \nabla c=\Delta c-c+n,&x\in \Omega ,~t>0,\\
		u_t+\kappa( u\cdot \nabla) u+\nabla P=\Delta u+n\nabla \phi ,&x\in \Omega ,~t>0,\\
		\nabla \cdot u=0 ,& x\in \Omega ,~t>0,
\end{cases}
\end{equation}
where $m>0$. In this case, to what extent nonlinear diffusion, together with a volume-filling chemotactic sensitivity,  influences the global solvability has attracted the attention of many researchers. For example, in two-dimensional bounded domains, for $\alpha=0$, Zheng and Ke \cite{32} established the existence of globally bounded weak solutions under the condition $m>1$. This threshold coincides with the critical condition $m+\alpha>2-\frac2N$ known for the corresponding chemotaxis system without fluid when $N=2$ \cite{39}. See \cite{LWX-16} for the simplified system ($\kappa=0$).
In three-dimensional bounded domains, again for $\alpha=0$, the existence of global weak solutions was first obtained by Zheng \cite{Z(17)} for $m>2$, and subsequently improved by Black \cite{B18} to the range $m>\frac53$. Moreover, Black \cite{B18} established the existence of global very weak solutions for $m>\frac43$. In the special case $\kappa=0$, Zheng \cite{34} proved that global weak solutions exist and remain bounded whenever $m>\frac43$. For the case $\alpha>0$, Black \cite{B(19)} showed that global
weak solutions exist under the conditions $m+2\alpha>\frac53$ and $m\ge1$, and that global
very weak solutions exist provided that $m+\alpha>\frac43$ and $m\ge1$. Independently, Li and Li \cite{LL(19)} derived the global existence of very weak solutions under the alternative assumptions $m+\alpha>\frac43$ and $m>\frac13$. Recently, Liu and Zheng \cite{LZ(25)} got that there exists at least one global very weak solution when $m+\alpha>\frac43$ and $m>0$, and at least one global weak solution if in addition $m+2\alpha>\frac53$. In the absence of the convective fluid term, i.e., $\kappa=0$, Peng and Xiang \cite{PX-17}
established the existence and boundedness of
global weak solutions when $m+2\alpha>2$ and $m >\frac34$. For related studies on the signal-consumption models, we refer the reader to \cite{I(15),NLK(23),WL(17),Winkler(18),ZK(22),ZQK(22),40} and the
references cited therein.

%{\bf Self-consistent chemotaxis-fluid system with production of chemoattractant.}
Francesco et al. \cite{M-A(10)} pointed out that a more realistic model should incorporate both the effect of gravity (potential force) on cells and the effect of the chemotactic force on the fluid, thereby extending \eqref{sys2} to the following self-consistent chemotaxis-Navier-Stokes system:
\begin{equation}\label{eq1.1}
	\begin{cases}
		n_t+u\cdot\nabla n=\Delta n^m-\nabla\cdot(n(1+n)^{-\alpha}\nabla c)+\nabla\cdot(n\nabla\phi), & x\in \Omega ,~t>0, \\
		c_t+u\cdot\nabla c=\Delta c-c+n, & x\in \Omega ,~t>0, \\
		u_t+\kappa(u\cdot \nabla)u+\nabla P=\Delta u-n\nabla\phi+n(1+n)^{-\alpha}\nabla c, & x\in \Omega ,~t>0, \\
		\nabla\cdot u=0, & x\in \Omega ,~t>0.
	\end{cases}
\end{equation}
In the case $m=1$, the third author of the present paper and Wang \cite{ZY(25)} showed that for any sufficiently regular initial data, the corresponding initial-boundary value problem admits at least one global weak
solution for $\alpha>\frac23$ in three dimensions. In contrast to the above system with signal production, the signal-consumption variant has received considerable attention; see, for instance, \cite{M-A(10),Y(20),Y-L(20),Z-Y-Y(23),LL(24)} for the case $\alpha=0$. In which, the existence of global weak solutions was obtained in \cite{Y(20),Z-Y-Y(23)} for $m>1$ when $N=2$, and in \cite{LL(24)} for $m>\frac53$ when $N=3$. In particular, in the three-dimensional setting with $\kappa=0$, \cite{Y-L(20)} relaxed the diffusion exponent condition to $m>\frac43$.

Motivated by the works \cite{32,Y(20),Z-Y-Y(23),40}, the purpose of the present paper is to investigate the global existence and boundedness of weak solutions to \eqref{eq1.1} with $\alpha=0$, i.e.,
\begin{equation}\label{e1}
\begin{cases}
n_t+u\cdot \nabla n=\Delta n^m-\nabla \cdot( n \nabla c ) +\nabla \cdot ( n\nabla \phi) ,&x\in \Omega ,~t>0,\\
c_t+u\cdot \nabla c=\Delta c-c+n,&x\in \Omega ,~t>0,\\
u_t+\kappa( u\cdot \nabla) u+\nabla P=\Delta u-n\nabla \phi +n\nabla c,&x\in \Omega ,~t>0,\\
\nabla \cdot u=0,&x\in \Omega ,~t>0,\\
\frac{\partial n^m}{\partial \nu}=0,\quad\frac{\partial c}{\partial \nu}=0,\quad u=0,&x\in\partial\Omega,~t>0,\\
n(x,0)=n_0(x),\quad c(x,0)=c_0(x), \quad u(x,0)=u_0(x),&x\in\Omega,
\end{cases}
\end{equation}
where $\Omega\subset\mathbb{R}^2$ is a bounded domain with smooth boundary, $\nu$ denotes the unit outward normal vector on $\partial\Omega$ and
\begin{equation}\label{1.5}
\phi\in W^{2,\infty}(\Omega), \quad \nabla\phi\cdot\nu =0~ \text{on} ~\partial\Omega.
\end{equation}
Assume throughout that the initial data $(n_0, c_0, u_0)$ fulfill
\begin{equation}\label{1.6}
\begin{cases}
n_0 \in C^\vartheta(\bar{\Omega}) & \text { with some} ~\vartheta\in(0,1) ~\text{and} ~n_0\ge0, n_0 \not \equiv 0 \text { on } \bar{\Omega}, \\
c_0 \in W^{1, \infty}(\Omega) & \text { with } c_0 \ge0 \text { and } c_0 \not \equiv 0 \text { on } \bar{\Omega}, \\
u_0 \in D(\mathcal{A}^\gamma) & \text { for some } \gamma \in(\frac{1}{2}, 1),
\end{cases}
\end{equation}
where $\mathcal{A}:=-\mathcal{P}\Delta$ denotes the realization of the Stokes operator in $L^2(\Omega;\mathbb{R}^2)$ with domain (see \cite{Y-M-Z(18)})
$$
D(\mathcal{A}):=W^{2,2}(\Omega;\mathbb{R}^2) \cap W_0^{1,2}(\Omega;\mathbb{R}^2) \cap L_\sigma^2(\Omega)
$$
with
$$
L_\sigma^2(\Omega)=\overline{C_{0, \sigma}^{\infty}(\Omega, \mathbb{R}^2)}^{\|\cdot\|_{L^2(\Omega)}}=\overline{\{\varphi \in C_0^{\infty}(\Omega, \mathbb{R}^2) ; \nabla \cdot \varphi=0\}}^{\|\cdot\|_{L^2(\Omega)}}
$$
and $\mathcal{P}$ is the Helmholtz projection from $L^2(\Omega;\mathbb{R}^2)$ to $L_\sigma^2(\Omega)$.

Our main results are stated as follows.
	
\begin{theorem}\label{th1}
Let $\Omega\subset\mathbb{R}^2$ be a bounded domain with smooth boundary. Assume that \eqref{1.5}--\eqref{1.6} hold and
\begin{equation*}%\label{eq1.1}
m>\frac{3}{2}.
\end{equation*}
Then the system \eqref{e1} has at least one global weak solution $(n, c, u, P)$ in the sense of Definition \ref{def2} below. Moreover, this solution is uniformly bounded in the sense that
\begin{equation*}%\label{e6}
\|n(\cdot, t)\|_{L^{\infty}(\Omega)}+\|c(\cdot, t)\|_{W^{1, \infty}(\Omega)}+\|u(\cdot, t)\|_{L^\infty(\Omega)} \leq C \quad {\rm for~ all}~  t>0
\end{equation*}
with some $C>0$.
\end{theorem}

The incorporation of the effects of gravity on cells and
of the chemotactic force on the fluid poses new mathematical challenges. In particular, a key issue is that, in the absence of
the chemotactic force on the fluid, the energy-type estimates for $u_\varepsilon$ similar to those stated in Lemma \ref{lemma3.5} below can be obtained directly for any $m>1$; see Lemma 3.2 in \cite{32}. In the present coupled framework, however, due to the presence of the additional term $n_\varepsilon\nabla c_\varepsilon$ in the third equation
of the regularized system \eqref{e9}, deriving such regularity for $u_\varepsilon$ requires the stronger condition
$m>\frac32$; see the proof of Lemma \ref{lemma3.5}. More precisely, in addition to Lemmas \ref{lemma3.1} and \ref{lemma3.2}, this derivation essentially relies on integration by parts together with the $\varepsilon$- and
$t$-uniform boundedness of $\|c_\varepsilon(\cdot,t)\|_{L^q(\Omega)}$ for $2<q<\infty$ when $\frac32<m\le2$, and of $\|c_\varepsilon(\cdot,t)\|_{L^\infty(\Omega)}$ when $m>2$. Once Lemma \ref{lemma3.5} is established, one can employ compactness arguments similar to those in \cite{32,40} to construct globally bounded weak solutions by passing to the limit in the regularized system \eqref{e9}.
Finally, as noted earlier, when the effect of gravity (potential force) on cells and the effect of the chemotactic force on the fluid are neglected, the global existence and boundedness of weak solutions to \eqref{e1} in two-dimensional bounded domains were established in \cite{32} for all $m>1$, which is optimal in view of the classical Keller-Segel critical threshold. Whether Theorem \ref{th1} remains valid for \eqref{e1} with $1<m\le\frac32$ is an open problem that we plan to address in future work.
	
The rest of the paper is organized as follows. Section \ref{ss2} presents some preliminary material, including the regularized system \eqref{e9} of \eqref{e1}. In Section \ref{ss3}, we establish
several $\varepsilon$-independent estimates for solutions of \eqref{e9}. Subsequently, in Section \ref{ss4}, we obtain the global existence of solutions to \eqref{e9} as well as their higher-order regularity properties. In the last section, we prove Theorem \ref{th1} by passing to the limit in the regularized systems.
	
% The title of section 2:
\section{Preliminaries}
\label{ss2}
	
In this section, we first construct a family of regularized problems to the system \eqref{e1}, then give the local existence of classical solutions to these problems and finally state a useful lemma.
	
Due to the difficulties caused by the nonlinear diffusion term $\Delta n^m$ and the strongly nonlinear term $(u\cdot\nabla)u$, we consider the following regularized problem of \eqref{e1} for any $\varepsilon\in (0,1)$:
\begin{equation}\label{e9}
\begin{cases}
n_{\varepsilon t}+u_\varepsilon \cdot \nabla n_\varepsilon=\Delta (n_\varepsilon+\varepsilon)^m-\nabla \cdot(n_\varepsilon \nabla c_\varepsilon)+\nabla\cdot ( n_\varepsilon\nabla \phi ),&x \in \Omega,~ t>0,
\\
c_{\varepsilon t}+u_\varepsilon \cdot \nabla c_\varepsilon=\Delta c_\varepsilon-c_\varepsilon+n_\varepsilon, & x \in \Omega, ~t>0,
\\
u_{\varepsilon t}+\nabla P_\varepsilon=\Delta u_\varepsilon-\kappa(Y_\varepsilon u_\varepsilon \cdot \nabla) u_\varepsilon-n_\varepsilon \nabla \phi+n_\varepsilon\nabla c_\varepsilon, &  x \in \Omega,~ t>0,
\\
\nabla \cdot u_\varepsilon=0, &  x \in \Omega, ~t>0,
\\
\nabla n_\varepsilon \cdot \nu=\nabla c_\varepsilon \cdot \nu=0, \quad u_\varepsilon=0, & x \in \partial \Omega,~ t>0,
\\
n_\varepsilon(x, 0)=n_0(x), \quad c_\varepsilon(x, 0)=c_0(x),\quad u_\varepsilon(x, 0)=u_0(x),& x \in \Omega,
\end{cases}
\end{equation}
where
$$
Y_\varepsilon \varphi:=(1+\varepsilon \mathcal{A})^{-1}\varphi \quad \text{for all}~ \varphi \in L_\sigma^2(\Omega)
$$
with $Y_\varepsilon$ the standard Yosida approximation of the Stokes operator.
	
The local existence and extensibility of classical solutions to the regularized problem \eqref{e9} then follow from standard arguments in the theory of chemotaxis-Navier-Stokes systems.
	
\begin{lemma}\label{lemma2.1}
Let $\Omega\subset\mathbb{R}^2$ be a bounded domain with smooth boundary, $m>1$ and \eqref{1.5}--\eqref{1.6} hold. Then for any $\varepsilon\in (0,1)$, there exist $T_{\max , \varepsilon}\in (0,\infty]$ and a classical solution $(n_\varepsilon, c_\varepsilon, u_\varepsilon, P_\varepsilon)$ to the problem \eqref{e9} in $\Omega\times (0,T_{\max,\varepsilon})$ such that
\begin{equation*}%\label{e10}
\begin{cases}
n_\varepsilon \in C^0(\bar{\Omega} \times[0, T_{\max , \varepsilon})) \cap C^{2,1}(\bar{\Omega} \times(0, T_{\max , \varepsilon})),
\\
c_\varepsilon \in C^0(\bar{\Omega} \times[0, T_{\max , \varepsilon})) \cap C^{2,1}(\bar{\Omega} \times(0, T_{\max , \varepsilon})),
\\
u_\varepsilon \in C^0(\bar{\Omega} \times[0, T_{\max , \varepsilon})) \cap C^{2,1}(\bar{\Omega} \times(0, T_{\max , \varepsilon})),
\\
P_\varepsilon \in C^{1,0}(\bar{\Omega} \times(0, T_{\max , \varepsilon})).
\end{cases}
\end{equation*}
Moreover, $n_\varepsilon$ and $c_\varepsilon$ are nonnegative in $\Omega\times(0, T_{\max , \varepsilon})$, and if $T_{\max , \varepsilon}<\infty$, then
\begin{equation}\label{e11}
\limsup _{t \nearrow  T_{\max , \varepsilon}}(\|n_\varepsilon(\cdot, t)\|_{L^{\infty}(\Omega)}+\|c_\varepsilon(\cdot, t)\|_{W^{1,\infty}(\Omega)}+\|\mathcal{A}^\gamma u_\varepsilon(\cdot, t)\|_{L^2(\Omega)})=\infty,
\end{equation}
where $\gamma$ is taken from \eqref{1.6}.
\end{lemma}
	
We end this section by stating a result concerning the boundedness of solutions to an ordinary differential inequality.
	
\begin{lemma}\label{lemma2.2}(\cite{TW(15)})
Let $T \in(0, \infty]$, $\sigma\in(0, T)$, $A>0$, and suppose that $y$ is a nonnegative absolutely continuous function on $[0, T)$ satisfying
\begin{equation*}
%%\label{e12}
y^{\prime}(t)+A y(t) \leq h(t)\quad \text {for  a.e. } t \in(0, T)
\end{equation*}
with some nonnegative function $h\in L_{\text {loc }}^1([0, T))$ for which there exists $B>0$ such that
$$
\int_t^{t+\sigma} h(s) ds \leq B\quad\text{for~all}~t\in[0, T-\sigma).
$$
Then
\begin{equation*}
%\label{q13}
y(t)\leq\max \left\{y(0)+B, \frac{B}{A\sigma}+2 B\right\} \quad\text{for~all}~ t\in(0, T).
\end{equation*}
\end{lemma}
	
\section{Some basic estimates for the regularized problems}
\label{ss3}
	
In this section we establish some
$\varepsilon$-independent estimates on $(n_\varepsilon,v_\varepsilon, u_\varepsilon)$, where $(n_\varepsilon, c_\varepsilon, u_\varepsilon, P_\varepsilon)$ solves \eqref{e9} in $\Omega\times (0,T_{\max,\varepsilon})$. To this end, we take
$\tau=\min\{1,T_{\max,\varepsilon}/6\}$ and adopt the convention: if $\tau<1$, i.e., $T_{\max,\varepsilon}<6$, then all the estimates of the form
$\int_t^{t+\tau}\cdots$ will be replaced by $\int_0^{T_{\max,\varepsilon}}\cdots$.
All the constants $C$, $C_i$ in what follows will be independent of $\varepsilon$ and may vary from line to line.

The fundamental estimates on $n_\varepsilon$ and $c_\varepsilon$ stated below follow immediately by integrating the first and second equations in \eqref{e9}.

\begin{lemma}\label{lemma3.1}
Let the assumptions \eqref{1.5}--\eqref{1.6} hold and $m>1$. Then the solution of \eqref{e9} satisfies
\begin{equation}\label{e13}
\int_{\Omega} n_\varepsilon=\int_{\Omega} n_0\quad\text{for all}~t \in(0, T_{\max , \varepsilon})
\end{equation}
and
\begin{equation}\label{e14}
\int_{\Omega} c_\varepsilon \leq \max \left\{\int_{\Omega} n_0, \int_{\Omega} c_0\right\}\quad\text{for all}~t \in(0, T_{\max , \varepsilon}).
\end{equation}
\end{lemma}

On the basis of Lemma \ref{lemma3.1}, one can derive the next lemma.
 %can be derived by an argument similar to that in the proof of Lemma 3.2 in \cite{34}.
	
\begin{lemma}\label{lemma3.2}
Let the assumptions \eqref{1.5}--\eqref{1.6} hold and $m>1$. Then the solution of \eqref{e9} satisfies
\begin{equation}\label{e16}
\int_{\Omega}(n_\varepsilon+\varepsilon)^{m-1}+\int_{\Omega} c_\varepsilon^2\leq C \quad \text{for all} ~t \in(0, T_{\max, \varepsilon})
\end{equation}
and
\begin{equation}\label{e17}
\int_t^{t+\tau}\int_{\Omega}\left[(n_\varepsilon+\varepsilon)^{2m-4}| \nabla n_\varepsilon |^2+|\nabla c_\varepsilon |^2\right]\leq C\quad \text{for all} ~t\in(0, T_{\max , \varepsilon}-\tau).
\end{equation}
\end{lemma}
	
\begin{proof}
For convenience, we divide the proof into two cases: (i) $m\neq2$, (ii) $m=2$.

{\bf Case (i) $m\ne2$}. First, multiplying the first equation in \eqref{e9} by ${\rm sgn}(m-2)(n_\varepsilon+\varepsilon)^{m-2}$
and using the fourth equation in \eqref{e9}, we obtain
\begin{equation}\label{eq3.1}
\begin{split}
&{\rm sgn}(m-2)\frac{1}{m-1}\frac{d}{dt}\int_{\Omega}(n_\varepsilon+\varepsilon)^{m-1}
+m|m-2|\int_{\Omega}(n_\varepsilon+\varepsilon)^{2m-4}|\nabla n_\varepsilon|^2
\\
=&|m-2|\int_{\Omega}n_\varepsilon(n_\varepsilon+\varepsilon)^{m-3}\nabla n_\varepsilon\cdot\nabla c_\varepsilon
-|m-2|\int_{\Omega}n_\varepsilon(n_\varepsilon+\varepsilon)^{m-3}\nabla n_\varepsilon\cdot\nabla\phi
\\
\le&|m-2|\int_{\Omega}(n_\varepsilon+\varepsilon)^{m-2}|\nabla n_\varepsilon||\nabla c_\varepsilon|+|m-2|\int_{\Omega}(n_\varepsilon+\varepsilon)^{m-2}|\nabla n_\varepsilon||\nabla\phi|
\end{split}
\end{equation}
for all $t\in (0,T_{\max,\varepsilon})$. Since a combination of Young's inequality and the fact that $\nabla\phi\in L^{\infty}(\Omega)$ yields
that
\begin{equation*}%\label{lll}
\begin{split}
&|m-2|\int_{\Omega}(n_\varepsilon+\varepsilon)^{m-2}|\nabla n_\varepsilon||\nabla c_\varepsilon|+|m-2|\int_{\Omega}(n_\varepsilon+\varepsilon)^{m-2}|\nabla n_\varepsilon||\nabla\phi|
\\
\leq&\frac{m|m-2|}{2}\int_{\Omega}(n_\varepsilon+\varepsilon)^{2m-4}|\nabla n_\varepsilon|^2
+\frac{|m-2|}{m}\int_{\Omega}|\nabla c_\varepsilon |^2
+C_1
\quad\text{for all}~t\in(0,T_{\max,\varepsilon}),
\end{split}
\end{equation*}
we further derive from \eqref{eq3.1} that
\begin{equation}\label{eq3.3}
\begin{split}
&{\rm sgn}(m-2)\frac{1}{m-1}\frac{d}{dt}\int_{\Omega}(n_\varepsilon+\varepsilon)^{m-1}
+\frac{m|m-2|}{2}\int_{\Omega}(n_\varepsilon+\varepsilon)^{2m-4}|\nabla n_\varepsilon|^2
\\
\le&\int_{\Omega}|\nabla c_\varepsilon|^2+C_1
\quad\text{for all}~t\in(0,T_{\max,\varepsilon}).
\end{split}
\end{equation}
		
Next, testing the second equation in \eqref{e9} by $c_\varepsilon$ and using the fourth equation in \eqref{e9} again, we get
\begin{equation}\label{eq3.4}
\frac{1}{2}\frac{d}{dt}\int_{\Omega} c_\varepsilon^{2}+
\int_{\Omega}|\nabla c_\varepsilon|^2
+\int_{\Omega} c_\varepsilon^2=\int_{\Omega}n_{\varepsilon}c_\varepsilon
\le\int_{\Omega}(n_\varepsilon+\varepsilon)c_\varepsilon
\quad\text{for all}~t\in(0,T_{\max,\varepsilon}).
\end{equation}
Fixing $1<\theta<\infty$ such that $ {\frac1\theta>2-m} $, by H\"{o}lder's inequality and Young's inequality we know that
\begin{equation*}
\int_{\Omega}(n_\varepsilon+\varepsilon)c_\varepsilon
\leq\|n_\varepsilon+\varepsilon\|_{L^\theta(\Omega)}\|c_\varepsilon\|_{L^{\frac{\theta}{\theta-1}}(\Omega)}
\leq\frac{1}{2}\|n_\varepsilon+\varepsilon\|_{L^\theta(\Omega)}^{2}
+\frac{1}{2}\|c_\varepsilon\|_{L^{\frac{\theta}{\theta-1}}(\Omega)}^{2}
\quad\text{for all}~t\in(0,T_{\max,\varepsilon}).
\end{equation*}
On the one hand, applying the Gagliardo-Nirenberg inequality, Young's inequality and \eqref{e14} gives that
\begin{equation*} %\label{3.10}
\frac{1}{2}\|c_\varepsilon\|_{L^{\frac{\theta}{\theta-1}}(\Omega)}^2
\le C_2\left(\|\nabla c_\varepsilon\| _{L^2( \Omega)}^{\frac{2}{\theta}}\|c_\varepsilon\| _{L^1( \Omega)}^{2({1-\frac{1}{\theta}})}+\|c_\varepsilon\| _{L^1( \Omega)}^2\right)
\le\frac{1}{4}\|\nabla c_\varepsilon\| _{L^2( \Omega)}^2+C_3
\end{equation*}
for all $t\in( 0,T_{\max,\varepsilon})$.
On the other hand, observing that $0<\frac{2}{m-1}(1-\frac{1}{\theta}) <2$, making use of the Gagliardo-Nirenberg inequality and Young's inequality again, with the help of \eqref{e13} we obtain
\begin{equation}\label{3.11}
\begin{split}
&\frac{1}{2}\|n_\varepsilon+\varepsilon\|_{L^{\theta}(\Omega)}^2
\\
=&\frac{1}{2}\left\|(n_\varepsilon+\varepsilon)^{m-1}\right\|_{L^{\frac{\theta}{m-1}}(\Omega)}^{\frac{2}{m-1}}
\\
\leq& C_4\left( \left\|\nabla( n_\varepsilon+\varepsilon)^{m-1} \right\|_{L^2( \Omega)}^{\frac{2}{m-1}(1-\frac{1}{\theta})}
\left\|(n_\varepsilon+\varepsilon)^{m-1}\right\|_{L^{\frac{1}{m-1}}(\Omega)}^{\frac{2}{(m-1)\theta}}+\left\|(n_\varepsilon+\varepsilon)^{m-1}\right\|_{L^{\frac{1}{m-1}}(\Omega)}^{\frac{2}{m-1}}\right)
\\
\leq&\frac{m|m-2|}{8}\int_{\Omega}(n_\varepsilon+\varepsilon)^{2m-4}|\nabla n_\varepsilon|^2+C_5
\quad\text{for all}~t\in(0,T_{\max,\varepsilon}).
\end{split}
\end{equation}
Thus, it follows from \eqref{eq3.4} that
\begin{equation} \label{3.12}
\frac{1}{2}\frac{d}{dt}\int_{\Omega} c_\varepsilon^{2}
+\frac34\int_{\Omega}|\nabla c_\varepsilon|^2
+\int_{\Omega} c_\varepsilon^2
\leq\frac{m|m-2|}{8}\int_{\Omega}(n_\varepsilon+\varepsilon)^{2m-4}|\nabla n_\varepsilon|^2+C_6
\end{equation}
for all $t\in(0,T_{\max,\varepsilon})$. Combining \eqref{eq3.3} and \eqref{3.12}, one finds that
\begin{equation} \label{3.13}
\begin{split}
&\frac{d}{dt}\int_{\Omega} c_\varepsilon^{2}
+\frac{1}{2}\int_{\Omega}|\nabla c_\varepsilon|^2
+2\int_{\Omega} c_\varepsilon^2
+{\rm sgn}(m-2)\frac{1}{m-1}\frac{d}{dt}\int_{\Omega}(n_\varepsilon+\varepsilon)^{m-1}
\\
&+\frac{m|m-2|}{4}\int_{\Omega}(n_\varepsilon+\varepsilon)^{2m-4}|\nabla n_\varepsilon|^2
\leq C_7
\quad\text{for all}~t\in(0,T_{\max,\varepsilon}).
\end{split}
\end{equation}
		
Now, if $m>2$, then ${\rm sgn}(m-2)=1$, and by the Gagliardo-Nirenberg inequality, Young's inequality and \eqref{e13},
\begin{equation*}
\begin{split}		
&\int_{\Omega}(n_\varepsilon+\varepsilon)^{m-1}
\\
=&\left\|(n_\varepsilon+\varepsilon)^{m-1}\right\|_{L^{1}(\Omega)}
\\
\leq& C_8\left( \left\|\nabla(n_\varepsilon+\varepsilon)^{m-1} \right\|_{L^2( \Omega)}^{\frac{m-2}{m-1}}
\left\|(n_\varepsilon+\varepsilon)^{m-1}\right\|_{L^{\frac{1}{m-1}}(\Omega)}^{\frac{1}{m-1}}
+\left\|(n_\varepsilon+\varepsilon)^{m-1}\right\|_{L^{\frac{1}{m-1}}(\Omega)}\right)
\\
\leq&\frac{m(m-2)}{4}\int_{\Omega}(n_\varepsilon+\varepsilon)^{2m-4}|\nabla n_\varepsilon|^2+C_9
\quad\text{for all}~t\in(0,T_{\max,\varepsilon}),
\end{split}
\end{equation*}
which together with \eqref{3.13} yields that
\begin{equation}\label{eq3.0}
\frac{d}{dt}\int_{\Omega} c_\varepsilon^{2}
+\frac{1}{2}\int_{\Omega}|\nabla c_\varepsilon|^2
+2\int_{\Omega} c_\varepsilon^2
+\frac{1}{m-1}\frac{d}{dt}\int_{\Omega}(n_\varepsilon+\varepsilon)^{m-1}
+\int_{\Omega}(n_\varepsilon+\varepsilon)^{m-1}+C_{10}
\end{equation}
for all $t\in(0,T_{\max,\varepsilon})$. As a straightforward consequence of \eqref{3.13} and
\eqref{eq3.0}, we arrive at \eqref{e16} and \eqref{e17}.
While if $m<2$, then ${\rm sgn}(m-2)=-1$ and \eqref{e13} immediately implies that
\begin{equation} \label{eq3.11}
\int_\Omega(n_\varepsilon+\varepsilon)^{m-1}\le C_{11}\quad\text{for~all}~ t\in( 0,T_{\max,\varepsilon}).
\end{equation}
Besides, we obtain from \eqref{3.13} that
\begin{equation} \label{3.15}
\begin{split}
&\frac{d}{dt}\int_{\Omega} c_\varepsilon^{2}
+\int_{\Omega} c_\varepsilon^2
\leq C_7+\frac{1}{m-1}\frac{d}{dt}\int_{\Omega}(n_\varepsilon+\varepsilon)^{m-1}
\quad\text{for all}~t\in(0,T_{\max,\varepsilon}).
\end{split}
\end{equation}
Thus, multiplying both sides of \eqref{3.15} by $e^t$ and integrating in time, with the help of \eqref{eq3.11}, one gets
\begin{equation*}
\begin{split}
&\int_{\Omega} c_\varepsilon^{2}
\leq\max\left\{\int_{\Omega} c_{0}^{2}, C_7\right\}+\frac{1}{m-1}\int_{\Omega}(n_\varepsilon+\varepsilon)^{m-1}
\leq C_{12}\quad\text{for all}~t\in(0,T_{\max,\varepsilon}).
\end{split}
\end{equation*}
Hence, \eqref{e16} holds true. Integrating \eqref{3.13} in time and employing \eqref{e16} yields \eqref{e17}.
		
{\bf Case (ii) $m=2$}. Based on the facts that $\nabla\phi\in L^{\infty}(\Omega)$ and $\int_\Omega n_{\varepsilon t}=0$, it follows from the first equation in \eqref{e9} that
\begin{equation*}
\begin{split}
&\frac {d}{dt}\int_{\Omega}(n_\varepsilon+\varepsilon)\ln(n_\varepsilon+\varepsilon)
+2\int_\Omega|\nabla n_\varepsilon|^{2}
\\
=&\int_{\Omega}\frac{n_\varepsilon}{n_\varepsilon+\varepsilon}\nabla n_\varepsilon\cdot\nabla c_\varepsilon
-\int_{\Omega}\frac{n_\varepsilon}{n_\varepsilon+\varepsilon}\nabla\phi\cdot\nabla n_\varepsilon
\\
\le&\int_{\Omega}|\nabla n_\varepsilon||\nabla c_\varepsilon|
+\|\nabla\phi\|_{L^\infty(\Omega)}\int_{\Omega}|\nabla n_\varepsilon|
\quad\text{for all}~t\in(0,T_{\max,\varepsilon}).
\end{split}
\end{equation*}
By using Young's inequality we further have
\begin{equation}\label{3.16}
\frac d{dt}\int_\Omega(n_\varepsilon+\varepsilon)\ln(n_\varepsilon+\varepsilon)
+\frac34\int_\Omega|\nabla n_\varepsilon|^2
\le\frac14\int_\Omega|\nabla c_\varepsilon|^2+C_{13}\quad\text{for all}~t\in(0,T_{\max,\varepsilon}).
\end{equation}
In addition, an argument similar to that in the proof of \eqref{3.12} shows that
\begin{equation}  \label{3.17}
\frac{1}{2}\frac{d}{dt}\int_{\Omega} c_\varepsilon^{2}
+\frac{1}{2}\int_{\Omega}|\nabla c_\varepsilon|^2
+\int_{\Omega} c_\varepsilon^2
\leq\frac{1}{2}\int_{\Omega}|\nabla n_\varepsilon|^2+C_{14}
\quad\text{for all}~t\in(0,T_{\max,\varepsilon}).
\end{equation}
A combination of \eqref{3.16} and \eqref{3.17} then gives
\begin{equation} \label{3.18}
\frac d{dt}\int_\Omega(n_\varepsilon+\varepsilon)\ln(n_\varepsilon+\varepsilon)
+\frac{1}{2}\frac{d}{dt}\int_{\Omega} c_\varepsilon^{2}
+\frac{1}{4}\int_{\Omega}|\nabla c_\varepsilon|^2
+\frac{1}{4}\int_{\Omega}|\nabla n_\varepsilon|^2
+\int_{\Omega} c_\varepsilon^2
\leq C_{15}
\end{equation}
for all $t\in(0,T_{\max,\varepsilon})$. Fixing $1<p<2$, using the fact that $\ln z<\frac1{p(p-1)}z^{p-1}$ for any $z>0$, the Gagliardo-Nirenberg inequality, Young's inequality and \eqref{e13}, one has
\begin{equation*}
\begin{split}
&\int_\Omega(n_\varepsilon+\varepsilon)\ln(n_\varepsilon+\varepsilon)
\\
\le&\frac{1}{p(p-1)} \int_\Omega(n_\varepsilon+\varepsilon)^{p}
\\
=&\frac{1}{p(p-1)}\|n_\varepsilon+\varepsilon\|^p_{L^p(\Omega)}
\\
\le& C_{16}\left(\|\nabla(n_\varepsilon+\varepsilon)\|_{L^2(\Omega)}^{p-1}\|n_\varepsilon+\varepsilon\|_{L^1(\Omega)}
+\|n_\varepsilon+\varepsilon\|^p_{L^1(\Omega)}\right)
\\
\le&\frac14\|\nabla n_\varepsilon\|^2_{L^2(\Omega)}+C_{17}
\quad\text{for~all}~ t\in( 0,T_{\max,\varepsilon}).
\end{split}
\end{equation*}
This, combined with \eqref{3.18}, yields that
\begin{equation}\label{eq3.01}
\frac d{dt}\int_\Omega(n_\varepsilon+\varepsilon)\ln(n_\varepsilon+\varepsilon)
+\int_\Omega(n_\varepsilon+\varepsilon)\ln(n_\varepsilon+\varepsilon)
+\frac{1}{2}\frac{d}{dt}\int_{\Omega} c_\varepsilon^{2}
+\frac{1}{2}\int_{\Omega} c_\varepsilon^2
\leq C_{18}
\end{equation}
for all $t\in(0,T_{\max,\varepsilon})$.
By integrating \eqref{eq3.01} in time we thus obtain
\begin{equation}\label{eq3.02}
\int_\Omega(n_\varepsilon+\varepsilon)\ln(n_\varepsilon+\varepsilon)
+\int_\Omega c_\varepsilon^2
\le C_{19}\quad\text{for~all}~ t\in( 0,T_{\max,\varepsilon}),
\end{equation}
from which we see that
$$
\int_\Omega c_\varepsilon^2
\le C_{20}\quad\text{for~all}~ t\in( 0,T_{\max,\varepsilon}).
$$
This together with \eqref{e13} proves \eqref{e16}. Finally, we derive
\eqref{e17} from \eqref{3.18} and \eqref{eq3.02}. The proof is complete.
\end{proof}

To obtain estimates for $u_\varepsilon$ similar to those above, we need a uniform bound of $c_\varepsilon$
with respect to $\varepsilon$ and $t$ in $L^q(\Omega)$ ($q>2$) when $1<m\le2$, and a uniform bound in $L^\infty(\Omega)$ when $m>2$. In fact, such a uniform bound in $L^q(\Omega)$ ($q>2$) holds for all $m>1$; see Lemma \ref{lemma3.3} below. Since its proof is similar to
that of Lemma 3.3 in \cite{32}, we omit it here.

\begin{lemma} \label{lemma3.3}
Let the assumptions \eqref{1.5}--\eqref{1.6} hold and $m>1$. Then for any $q>2$, there exists a positive constant $C(q)$, depending on $q$ but independent of $\varepsilon$, such that
\begin{equation} \label{L3.3}
\|c_\varepsilon(\cdot,t)\|_{L^q(\Omega)}\le C(q)
\quad\text{for all}~ t\in(0, T_{\max,\varepsilon}).
\end{equation}
\end{lemma}

Now we establish the uniform bound of $c_\varepsilon$
with respect to $\varepsilon$ and $t$ in $L^\infty(\Omega)$ provided that $m>2$.

\begin{lemma} \label{lemma3.4}
Assume that \eqref{1.5} and \eqref{1.6} hold. Let $m>2$. Then the solution of \eqref{e9} fulfills
\begin{equation} \label{L3.4}
\|c_\varepsilon(\cdot,t)\|_{L^{\infty}(\Omega)}\le C
\quad\text{for all}~ t\in(0, T_{\max,\varepsilon}).
\end{equation}
\end{lemma}

\begin{proof}
Set $p_j:=2^j$, $j=0,1,2,\cdots$, and
\begin{equation}\label{3.29}
M_j(T):=1+\max_{t\in[0,T]}\int_{\Omega}c_\varepsilon^{p_j}(\cdot,t)\quad
{\rm for}~j\ge0~{\rm and}~T\in(0,T_{\max,\varepsilon}).
\end{equation}
Then for $j\ge1$, testing the second equation in \eqref{e9} by $c_\varepsilon^{p_j-1}$ and using the fourth equation in \eqref{e9} gives that
\begin{equation} \label{3.26}
\frac{1}{p_j}\frac{d}{dt}\int_{\Omega}c_\varepsilon^{p_j}
+(p_j-1)\int_{\Omega}c_\varepsilon^{p_j-2}|\nabla c_\varepsilon|^2
+\int_{\Omega}c_\varepsilon^{p_j}
\le\int_{\Omega}c_\varepsilon^{p_j-1}(n_\varepsilon+\varepsilon)
\quad{\rm for~all}~t\in(0,T].
\end{equation}
On the one hand, given $j\ge1$,
\begin{equation}\label{eq3.03}
(p_j-1)\int_{\Omega}c_\varepsilon^{p_j-2}|\nabla c_\varepsilon|^2
=(p_j-1)\left(\frac2{p_j}\right)^2\int_{\Omega}\left|\nabla c_\varepsilon^\frac{p_j}{2}\right|^2
\ge\frac{2}{p_j}\int_{\Omega}\left|\nabla c_\varepsilon^\frac{p_j}{2}\right|^2
\quad\text{for all}~ t\in(0, T].
\end{equation}
On the other hand, since $m>2$, applying H\"{o}lder's inequality, \eqref{e16}, the Gagliardo-Nirenberg inequality, Young's inequality
and \eqref{3.29}, we see that for all $j\ge1$ and $t\in(0,T]$,
\begin{equation} \label{3.28}
\begin{split}
&\int_{\Omega}c_\varepsilon^{p_j-1}(n_\varepsilon+\varepsilon)
\\
\le&\left(\int_{\Omega}c_\varepsilon^{\frac{m-1}{m-2}(p_j-1)}\right)^{\frac{m-2}{m-1}}
\left(\int_{\Omega}(n_\varepsilon+\varepsilon)^{m-1}\right)^{\frac{1}{m-1}}
\\	
\le&C_1\left\|c_\varepsilon^\frac{p_j}{2}\right\|_{L^{\frac{2(m-1)(p_j-1)}{p_j(m-2)}}(\Omega)}^{\frac{2(p_j-1)}{p_j}}
\\
\le&C_2\left(\left\|\nabla c_\varepsilon^\frac{p_j}{2}\right\|_{L^2(\Omega)}^{\frac{2(p_j-1)\theta_j}{p_j}}
\left\| c_\varepsilon^\frac{p_j}{2}\right\|_{L^1(\Omega)}^{\frac{2(p_j-1)(1-\theta_j)}{p_j}}
+\left\| c_\varepsilon^\frac{p_j}{2}\right\|_{L^1(\Omega)}^{\frac{2(p_j-1)}{p_j}}
\right)
\\
\le&\frac2{p_j}\int_{\Omega}\left|\nabla c_\varepsilon^\frac{p_j}{2}\right|^2
+C_3\left(\frac{p_j}2\right)^{\frac{(p_j-1)\theta_j}{p_j-(p_j-1)\theta_j}}
\left\| c_\varepsilon^\frac{p_j}{2}\right\|_{L^1(\Omega)}^{\frac{2(p_j-1)(1-\theta_j)}{p_j-(p_j-1)\theta_j}}
+C_2\left\| c_\varepsilon^\frac{p_j}{2}\right\|_{L^1(\Omega)}^{\frac{2(p_j-1)}{p_j}}
\\
\le&\frac2{p_j}\int_{\Omega}\left|\nabla c_\varepsilon^\frac{p_j}{2}\right|^2
+C_3\left(\frac{p_j}2\right)^{\frac{(p_j-1)\theta_j}{p_j-(p_j-1)\theta_j}}
M_{j-1}^{\frac{2(p_j-1)(1-\theta_j)}{p_j-(p_j-1)\theta_j}}(T)
+C_2M_{j-1}^{\frac{2(p_j-1)}{p_j}}(T)
\end{split}
\end{equation}
with $\theta_j=1-\frac{p_j(m-2)}{2(m-1)(p_j-1)}\in(0,1)$.
Noticing that for $j\ge1$,
$$
\frac{2(p_j-1)(1-\theta_j)}{p_j-(p_j-1)\theta_j}\le\frac{2(p_j-1)}{p_j}\le2,
$$
$$
\frac{(p_j-1)\theta_j}{p_j-(p_j-1)\theta_j}=\frac{m p_j-2(m-1)}{2(m-1)+(m-2)p_j}\le\frac{m}{m-2},
$$
and $M_{j-1}(T)\ge1$,	
one can further obtain from \eqref{3.28} that
\begin{equation} \label{3.32}
\int_{\Omega}c_\varepsilon^{p_j-1}(n_\varepsilon+\varepsilon)
\le\frac2{p_j}\int_{\Omega}\left|\nabla c_\varepsilon^\frac{p_j}{2}\right|^2
+C_4p_j^{\frac{m}{m-2}}
M_{j-1}^2(T)\quad\text{for all}~ t\in(0, T].
\end{equation}
Combining \eqref{3.26}, \eqref{eq3.03} and \eqref{3.32}, we thus get
\begin{equation*}
\label{3.33}
\frac{d}{dt}\int_{\Omega}c_\varepsilon^{p_j}+p_j\int_{\Omega}c_\varepsilon^{p_j}
\le C_4 p_j^{\frac{m}{m-2}+1}M_{j-1}^2(T)
\quad\text{for all}~ t\in(0, T],
\end{equation*}
from which it follows that
\begin{equation*}
\int_{\Omega}c_\varepsilon^{p_j}
\le\max\left\{\int_{\Omega}c_0^{p_j},C_4 p_j^{\frac{m}{m-2}}M_{j-1}^2(T)\right\}
\quad\text{for all}~ t\in(0, T].
\end{equation*}
Hence, for each $j\ge1$ and any $T\in(0, T_{\max,\varepsilon})$, we have
\begin{equation}\label{eq3.04}
M_j(T)\le 1+\max\left\{\int_{\Omega}c_0^{p_j},C_4p_j^{\frac{m}{m-2}}M_{j-1}^2(T)\right\}.
\end{equation}

In the following, denoting
\begin{equation*}
M_j:=\sup_{0<T<T_{\max,\varepsilon}} M_j(T)
\quad{\rm for}~j\ge0,
\end{equation*}
which is well-defined by Lemma \ref{lemma3.3}, we see from \eqref{eq3.04} that
\begin{equation}\label{3.38}
M_j\le 1+\max\left\{\int_{\Omega}c_0^{p_j},C_4 p_j^{\frac{m}{m-2}}M_{j-1}^2\right\}\quad{\rm for~all}~j\ge1.
\end{equation}
If there exists a subsequence of $\{j\}_{j=1}^{\infty}$, denoted by $\{j_k\}_{k=1}^{\infty}$, such that
\begin{equation*}
\max\left\{\int_{\Omega}c_0^{p_{j_k}},C_4 p_{j_k}^{\frac{m}{m-2}}M_{j_k-1}^2\right\}=\int_{\Omega}c_0^{p_{j_k}}
\quad{\rm for~all}~k\ge1,
\end{equation*}
then it follows from \eqref{3.38} that
\begin{equation}\label{eq3.05}
\left(\int_{\Omega}c_\varepsilon^{p_{j_k}}\right)^{\frac1{p_{j_k}}}
\le\left(\int_{\Omega}c_0^{p_{j_k}}\right)^{\frac1{p_{j_k}}}
\quad{\rm for~all}~t\in(0,T_{\max,\varepsilon})~{\rm and}~k\ge1.
\end{equation}
Sending $k\to\infty$ in \eqref{eq3.05}, we conclude that	$\|c_\varepsilon(\cdot,t)\|_{L^{\infty}(\Omega)}\le\|c_0\|_{L^{\infty}(\Omega)}$ for all $t\in(0,T_{\max,\varepsilon})$.
Otherwise, there exists some positive integer $j_0$ such that
\begin{equation*}
\max\left\{\int_{\Omega}c_0^{p_j},C_4 p_j^{\frac{m}{m-2}}M_{j-1}^2\right\}
=C_4 p_j^{\frac{m}{m-2}}M_{j-1}^2\quad{\rm for~all}~j\ge j_0.
\end{equation*}
Combining this with \eqref{3.38} and the fact that $M_{j-1}\ge1$ for $j\ge j_0$, one can find $C_5>1$ fulfilling
\begin{equation*}
M_j\le C_5^jM_{j-1}^2\quad{\rm for~all}~j\ge j_0.
\end{equation*}
By a direct computation, we then get
\begin{equation*}
M_{j_0+k}\le C_5^{j_0+k+2(j_0+k-1)+2^2(j_0+k-2)+2^3(j_0+k-3)+\cdots+2^k j_0}M_{j_0-1}^{2^{k+1}}
\quad{\rm for~all}~k\ge0.
\end{equation*}
This implies that
\begin{equation}\label{eq3.06}
\begin{split}
\left(\int_\Omega c_\varepsilon^{p_{j_0+k}}\right)^{\frac1{p_{j_0+k}}}
\le&M_{j_0+k}^{\frac1{p_{j_0+k}}}
\\		
\le&C_5^{\frac{j_0+k+2(j_0+k-1)+2^2(j_0+k-2)+2^3(j_0+k-3)+\cdots+2^k j_0}{2^{j_0+k}}}M_{j_0-1}^{\frac{2^{k+1}}{2^{j_0+k}}}	
\\		
=&C_5^{\frac{2^{k+1}(j_0+1)-2-(j_0+k)}{2^{j_0+k}}}M_{j_0-1}^{\frac{1}{2^{j_0-1}}}	
\\
\le&C_5^{\frac{j_0+1}{2^{j_0-1}}}M_{j_0-1}^{\frac{1}{2^{j_0-1}}}	
\quad\text{for all}~ t\in(0, T_{\max,\varepsilon})~{\rm and}~k\ge0.
\end{split}
\end{equation}
Letting $k\to\infty$ in \eqref{eq3.06},	we therefore obtain
$$
\|c_\varepsilon(\cdot,t)\|_{L^{\infty}(\Omega)}\le C_5^{\frac{j_0+1}{2^{j_0-1}}}M_{j_0-1}^{\frac{1}{2^{j_0-1}}}	
\quad\text{for all}~ t\in(0, T_{\max,\varepsilon}),
$$
which together with \eqref{L3.3} completes the proof of this lemma.
\end{proof}
	
Thanks to Lemmas \ref{lemma3.3} and \ref{lemma3.4}, we are able to derive the following estimates for $u_\varepsilon$.
	
\begin{lemma}\label{lemma3.5}
Let the assumptions \eqref{1.5}--\eqref{1.6} hold and $m>\frac{3}{2}$. Then the solution of \eqref{e9} satisfies
\begin{equation}
\label{L3.51}
\int_\Omega|u_\varepsilon|^2\le C\quad\text{for all}~ t\in(0, T_{\max,\varepsilon})
\end{equation}
and
\begin{equation}
\label{L3.52}
\int_t^{t+\tau}\int_\Omega|\nabla u_\varepsilon|^2\le C\quad\text{for all}~ t\in(0, T_{\max,\varepsilon}-\tau).
\end{equation}
\end{lemma}
	
\begin{proof}
Taking $u_\varepsilon$ as a test function in the third equation in \eqref{e9} and using $\nabla\cdot u_\varepsilon=0$ in $\Omega\times(0,T_{\max,\varepsilon})$ yields that
\begin{equation}\label{3.41}
\frac{1}{2}\frac{d}{dt}\int_{\Omega}|u_\varepsilon|^{2}
+\int_{\Omega}|\nabla u_\varepsilon|^2
=-\int_{\Omega}n_\varepsilon\nabla \phi\cdot u_\varepsilon
+\int_{\Omega}n_\varepsilon\nabla c_\varepsilon\cdot u_\varepsilon
\quad\text{for all}~ t\in(0, T_{\max,\varepsilon}).
\end{equation}
Choose $1<\theta_1<\infty$ such that $\frac1{\theta_1}>2-m$. Then one can apply H\"{o}lder's inequality, \eqref{1.5}, the Sobolev embedding theorem, the Poincar\'e inequality, Young's inequality, the Gagliardo-Nirenberg inequality and \eqref{e13} to obtain
\begin{equation}\label{3.42}
\begin{split}
-\int_{\Omega}n_\varepsilon\nabla\phi\cdot u_\varepsilon
&\leq\|\nabla\phi\|_{L^{\infty}(\Omega)}\|n_\varepsilon+\varepsilon\|_{L^{\theta_1}(\Omega)}
\|u_\varepsilon\|_{L^{\frac{\theta_1}{\theta_1-1}}(\Omega)}
\\
&\leq C_1\|n_\varepsilon+\varepsilon\|_{L^{\theta_1}(\Omega)}\|\nabla u_\varepsilon \|_{L^2(\Omega)}
\\
&\leq\frac14\|\nabla u_\varepsilon \|_{L^2(\Omega)}^{2}+C_2\|n_\varepsilon+\varepsilon\|_{L^{\theta_1}(\Omega)}^{2}
\\
&\leq\frac14\|\nabla u_\varepsilon \|_{L^2(\Omega)}^{2}+\int_{\Omega}(n_\varepsilon+\varepsilon)^{2m-4}|\nabla n_\varepsilon|^2+C_3
\quad\text{for~all}~ t\in(0,T_{\max,\varepsilon}),
\end{split}
\end{equation}
where we have employed an argument very similar to that in the derivation of \eqref{3.11}. In order to estimate the second term on the right hand side of \eqref{3.41}, we treat the two cases: $\frac{3}{2}<m\le2$ and $m>2$ separately.

{\bf Case (i) $\frac{3}{2}<m\le2$}. Taking $1<\theta_2<\min\{2,\frac2{5-2m}\}$, by the fourth equation in \eqref{e9}, the integration by parts, H\"{o}lder's inequality, the Sobolev embedding theorem, the Poincar\'e inequality and Young's inequality, we derive
\begin{equation}\label{3.44}
\begin{split}
\int_{\Omega}n_\varepsilon\nabla c_\varepsilon\cdot u_\varepsilon
=&-\int_{\Omega}c_\varepsilon\nabla n_\varepsilon\cdot u_\varepsilon
\\
\le&\int_{\Omega}c_\varepsilon|\nabla n_\varepsilon||u_\varepsilon|
\\
\le&\left(\int_{\Omega}|u_\varepsilon|^{\frac{\theta_2}{\theta_2-1}}\right)^{\frac{\theta_2-1}{\theta_2}}
\left(\int_{\Omega}c_\varepsilon^{\theta_2}|\nabla n_\varepsilon|^{\theta_2}\right)^\frac{1}{\theta_2}
\\
\le&C_4\left(\int_{\Omega}|\nabla u_\varepsilon|^2\right)^\frac{1}{2}
\left(\int_{\Omega}c_\varepsilon^{\theta_2}|\nabla n_\varepsilon|^{\theta_2}\right)^\frac{1}{{\theta_2}}
\\
\le&\frac{1}{4}\int_{\Omega}|\nabla u_\varepsilon|^2
+C_5\left(\int_{\Omega}c_\varepsilon^{\theta_2}|\nabla n_\varepsilon|^{\theta_2}\right)^{\frac{2}{\theta_2}}
\quad\text{for~all}~t\in( 0,T_{\max,\varepsilon}).
\end{split}
\end{equation}
Making use of H\"{o}lder's inequality, \eqref{e13} and Lemma \ref{lemma3.3}, we further know that
\begin{equation} \label{3.45}
\begin{split}
&C_5\left(\int_{\Omega}c_\varepsilon^{\theta_2}|\nabla n_\varepsilon|^{\theta_2}\right)^{\frac{2}{\theta_2}}
\\
=&C_5\left(\int_\Omega c_\varepsilon^{\theta_2}(n_\varepsilon+\varepsilon)^{(2m-4)\frac{\theta_2}2}
(n_\varepsilon+\varepsilon)^{(4-2m)\frac{\theta_2}2}|\nabla n_\varepsilon|^{\theta_2}\right)^{\frac2{\theta_2}}
\\
\le&C_5\left(\int_\Omega(n_\varepsilon+\varepsilon)^{2m-4}|\nabla n_\varepsilon|^2\right)
\left(\int_\Omega c_\varepsilon^{\frac{2\theta_2}{2-\theta_2}}(n_\varepsilon+\varepsilon)^{\frac{(4-2m)\theta_2}{2-\theta_2}}\right)
^{\frac{2-\theta_2}{\theta_2}}
\\
\le&C_5\left(\int_\Omega n_\varepsilon+\varepsilon\right)^{4-2m}
\left(\int_\Omega c_\varepsilon^{\frac{2\theta_2}{2-(5-2m)\theta_2}}\right)^{\frac{2-(5-2m)\theta_2}{\theta_2}}
\int_\Omega(n_\varepsilon+\varepsilon)^{2m-4}|\nabla n_\varepsilon|^2
\\
\le&C_6\int_\Omega(n_\varepsilon+\varepsilon)^{2m-4}|\nabla n_\varepsilon|^2
\quad\text{for~all}~t\in( 0,T_{\max,\varepsilon}).
\end{split}
\end{equation}
By combining \eqref{3.41}--\eqref{3.45} we obtain
\begin{equation}\label{eq3.07}
\frac{d}{dt}\int_{\Omega}|u_\varepsilon|^{2}
+\int_{\Omega}|\nabla u_\varepsilon|^2
\le 2(C_6+1)\int_{\Omega}(n_\varepsilon+\varepsilon)^{2m-4}|\nabla n_\varepsilon|^2+2C_3
\quad\text{for all}~ t\in(0, T_{\max,\varepsilon}).
\end{equation}
In view of \eqref{e17}, applying the Poincar\'e inequality and Lemma \ref{lemma2.2} to \eqref{eq3.07} gives \eqref{L3.51} immediately. Finally, integrating \eqref{eq3.07} in time and using \eqref{L3.51} and \eqref{e17} yields \eqref{L3.52}.

{\bf Case (ii) $m>2$}. In this case, by choosing $\theta_3\in(1,4)$ satisfying $\theta_3(7-2m)<4$ one can get
\begin{equation} \label{3.47}
\begin{split}
\int_{\Omega}n_\varepsilon\nabla c_\varepsilon\cdot u_\varepsilon
\le&\left(\int_{\Omega}|u_\varepsilon|^{\frac{\theta_3}{\theta_3-1}}\right)^{\frac{\theta_3-1}{\theta_3}}
\left(\int_{\Omega}n_\varepsilon^{\theta_3}|\nabla c_\varepsilon|^{\theta_3}\right)^\frac{1}{\theta_3}
\\
\le&\frac{1}{4}\int_{\Omega}|\nabla u_\varepsilon|^2
+C_7\left(\int_{\Omega}n_\varepsilon^{\theta_3}|\nabla c_\varepsilon|^{\theta_3}\right)^{\frac{2}{{\theta_3}}}
\quad\text{for~all}~t\in( 0,T_{\max,\varepsilon}).
\end{split}
\end{equation}
Observe that a combination of the Gagliardo-Nirenberg inequality, Lemma \ref{lemma3.4} and the elliptic regularity theory shows that
\begin{equation}
\label{3.48}
\begin{split}
\int_{\Omega}|\nabla c_\varepsilon|^4
&\le C_8\|D^2c_\varepsilon\|_{L^2(\Omega)}^2 \|c_\varepsilon\|_{L^{\infty}(\Omega)}^2
+C_8\|c_\varepsilon\|_{L^{\infty}(\Omega)}^4
\\
&\le C_9\|D^2c_\varepsilon\|_{L^2(\Omega)}^2
+C_9
\\
&\le C_9\|c_\varepsilon\|_{W^{2,2}(\Omega)}^2+C_9
\\
&\le C_{10} \left( \|\Delta c_\varepsilon\|_{L^2(\Omega)}^2+1 \right)
\quad\text{for all}~ t\in(0, T_{\max,\varepsilon}).
\end{split}
\end{equation}
Thus, using H\"{o}lder's inequality, Young's inequality, \eqref{3.48}, the Gagliardo-Nirenberg inequality and \eqref{e13}, we further deduce that
\begin{equation} \label{3.49}
\begin{split}
&C_7\left(\int_{\Omega}n_\varepsilon^{\theta_3}|\nabla c_\varepsilon|^{\theta_3}\right)^{\frac{2}{{\theta_3}}}
\\
\le& C_7\left(\int_{\Omega}|\nabla c_\varepsilon|^4\right)^{\frac12}
\left(\int_{\Omega}(n_\varepsilon+\varepsilon)^{\frac{4\theta_3}{4-\theta_3}}\right)^\frac{4-\theta_3}{2\theta_3}
\\
\le& \frac{1}{12C_{10}^2} \int_{\Omega}|\nabla c_\varepsilon|^4
+C_{11}\left(\int_{\Omega}(n_\varepsilon+\varepsilon)^{\frac{4\theta_3}{4-\theta_3}}\right)^\frac{4-\theta_3}{\theta_3}
\\
\le& \frac{1}{12C_{10}}\int_{\Omega}|\Delta c_\varepsilon|^2
+C_{11}\left\|(n_\varepsilon+\varepsilon)^{m-1}\right\|^\frac{4}{m-1}_{L^{\frac{4\theta_3}{(m-1)(4-\theta_3)}}(\Omega)}
+\frac{1}{12C_{10}}
\\
\le&C_{12}\left(\left\|\nabla(n_\varepsilon+\varepsilon)^{m-1}\right\|_{L^2(\Omega)}^{\frac{5\theta_3-4}{(m-1)\theta_3}}
\left\|(n_\varepsilon+\varepsilon)^{m-1}\right\|_{L^{\frac{1}{m-1}}(\Omega)}^{\frac{4-\theta_3}{(m-1)\theta_3}}+\left\|(n_\varepsilon+\varepsilon)^{m-1}\right\|_{L^{\frac{1}{m-1}}(\Omega)}^{\frac{4}{m-1}}\right)
\\
&+\frac{1}{12C_{10}}\int_{\Omega}|\Delta c_\varepsilon|^2+\frac{1}{12C_{10}}
\\
\le& \frac{1}{12C_{10}}\int_{\Omega}|\Delta c_\varepsilon|^2+\int_{\Omega}(n_\varepsilon+\varepsilon)^{2m-4}|\nabla n_\varepsilon |^2+C_{13}
\quad\text{for all}~ t\in(0, T_{\max,\varepsilon}),
\end{split}
\end{equation}
where we have employed the fact that $\frac{5\theta_3-4}{(m-1)\theta_3}<2$. Collecting \eqref{3.41}, \eqref{3.42}, \eqref{3.47} and \eqref{3.49}, we are led to the estimate:
\begin{equation} \label{3.51}
\frac{d}{dt}\int_{\Omega}|u_\varepsilon|^2
+\int_{\Omega}|\nabla u_\varepsilon|^2
\le \frac{1}{6C_{10}}\int_{\Omega}|\Delta c_\varepsilon|^2
+4\int_{\Omega}(n_\varepsilon+\varepsilon)^{2m-4}|\nabla n_\varepsilon |^2
+C_{14}\quad\text{for all}~ t\in(0, T_{\max,\varepsilon}).
\end{equation}

To proceed further, we need an estimate for $\|\Delta c_\varepsilon\|_{L^2(\Omega)}^2$. For this purpose, testing the second equation in \eqref{e9} with $-\Delta c_\varepsilon$, integrating over $\Omega$ and noticing that
\begin{equation*}
\int_{\Omega}\nabla c_\varepsilon\cdot(D^2c_{\varepsilon}u_\varepsilon)
=\frac{1}{2}\int_{\Omega}u_\varepsilon\cdot\nabla|\nabla c_\varepsilon|^2
=\frac{1}{2}\int_{\Omega}\nabla\cdot(|\nabla c_\varepsilon|^2 u_\varepsilon)
=0\quad\text{for all}~ t\in(0, T_{\max,\varepsilon}),
\end{equation*}
we have
\begin{equation} \label{3.52}
\begin{split}
&\frac{1}{2}\frac{d}{dt}\int_{\Omega}|\nabla c_\varepsilon|^2
+\int_{\Omega}|\Delta c_\varepsilon|^2
+\int_{\Omega}|\nabla c_\varepsilon|^2
\\
=&-\int_{\Omega}n_\varepsilon\Delta c_\varepsilon
-\int_{\Omega}\nabla c_\varepsilon\cdot\nabla(u_\varepsilon\cdot\nabla c_\varepsilon)
\\
=&-\int_{\Omega}n_\varepsilon\Delta c_\varepsilon
-\int_{\Omega}\nabla c_\varepsilon\cdot(\nabla u_\varepsilon\nabla c_\varepsilon)
-\int_{\Omega}\nabla c_\varepsilon\cdot(D^2c_{\varepsilon}u_\varepsilon)
\\
=&-\int_{\Omega}n_\varepsilon\Delta c_\varepsilon
-\int_{\Omega}\nabla c_\varepsilon\cdot(\nabla u_\varepsilon\nabla c_\varepsilon)
\\
\le&\frac14\int_{\Omega}|\Delta c_\varepsilon|^2+\int_{\Omega}(n_\varepsilon+\varepsilon)^2
+\int_{\Omega}|\nabla c_\varepsilon|^2|\nabla u_\varepsilon|
\\
\le&\frac14\int_{\Omega}|\Delta c_\varepsilon|^2+\int_{\Omega}(n_\varepsilon+\varepsilon)^2
+\frac{1}{4C_{10}}\int_{\Omega}|\nabla c_\varepsilon|^4
+C_{10}\int_{\Omega}|\nabla u_\varepsilon|^2
\\
\le&\frac12\int_{\Omega}|\Delta c_\varepsilon|^2+\int_{\Omega}(n_\varepsilon+\varepsilon)^2
+C_{10}\int_{\Omega}|\nabla u_\varepsilon|^2+\frac{1}{4}
\quad\text{for all}~ t\in(0, T_{\max,\varepsilon}),
\end{split}
\end{equation}
where the last inequality holds due to \eqref{3.48}. Besides, by using the Gagliardo-Nirenberg inequality, \eqref{e13} and Young's inequality we see that
\begin{equation*}  %\label{3.55}
\begin{split}
\int_{\Omega}(n_\varepsilon+\varepsilon)^2
=&\left\|(n_\varepsilon+\varepsilon)^{m-1}\right\|^\frac{2}{m-1}_{L^{\frac{2}{m-1}}(\Omega)}
\\
\le&C_{15}\left(\left\|\nabla(n_\varepsilon+\varepsilon)^{m-1}\right\|_{L^2(\Omega)}^{\frac{1}{m-1}}
\left\|(n_\varepsilon+\varepsilon)^{m-1}\right\|_{L^{\frac{1}{m-1}}(\Omega)}^{\frac{1}{m-1}}
+\left\|(n_\varepsilon+\varepsilon)^{m-1}\right\|_{L^{\frac{1}{m-1}}(\Omega)}^{\frac{2}{m-1}}\right)
\\
\le&\int_{\Omega}(n_\varepsilon+\varepsilon)^{2m-4}| \nabla n_\varepsilon |^2+C_{16}
\quad\text{for all}~ t\in(0, T_{\max,\varepsilon}).
\end{split}
\end{equation*}
Substituting this into \eqref{3.52}, we obtain
\begin{equation} \label{3.57}
\frac{d}{dt}\int_{\Omega}|\nabla c_\varepsilon|^2
+\int_{\Omega}|\Delta c_\varepsilon|^2
+2\int_{\Omega} |\nabla c_\varepsilon|^2
\le 2C_{10}\int_{\Omega}|\nabla u_\varepsilon|^2
+2\int_{\Omega}(n_\varepsilon+\varepsilon)^{2m-4}|\nabla n_\varepsilon |^2
+C_{17}
\end{equation}
for all $t\in(0, T_{\max,\varepsilon})$.

Now, we compute $3C_{10}\times\eqref{3.51}+\eqref{3.57}$ to derive
\begin{equation} \label{3.58}
\begin{split}
&\frac{d}{dt}\left(\int_{\Omega}|\nabla c_\varepsilon|^2+3C_{10}\int_{\Omega}|u_\varepsilon|^2\right)
+2\int_{\Omega}|\nabla c_\varepsilon|^2
+C_{10}\int_{\Omega}|\nabla u_\varepsilon|^2
+\frac12\int_{\Omega}|\Delta c_\varepsilon|^2
\\
\le&(12C_{10}+2)\int_{\Omega}(n_\varepsilon+\varepsilon)^{2m-4}|\nabla n_\varepsilon|^2
+3C_{10}C_{14}+C_{17}\quad\text{for all}~ t\in(0, T_{\max,\varepsilon}).
\end{split}
\end{equation}
In view of \eqref{e17}, by applying Lemma \ref{lemma2.2} to \eqref{3.58} we therefore arrive at \eqref{L3.51}; \eqref{3.58}, combined with \eqref{L3.51} and \eqref{e17}, implies \eqref{L3.52}. The proof is complete.
\end{proof}

When $m>2$, the proof of Lemma \ref{lemma3.5} also shows the uniform boundedness in $\varepsilon$ and $t$ of $\int_\Omega|\nabla c_\varepsilon|^2$ and $\int_t^{t+\tau}\int_{\Omega}|\Delta c_\varepsilon|^2$. The next lemma extends these bounds to all $m>\frac{3}{2}$, and moreover provides higher-order estimates for $n_\varepsilon$.

\begin{lemma}\label{lemma3.6}
Let the assumptions \eqref{1.5}--\eqref{1.6} hold and $m>\frac{3}{2}$. Then the solution of \eqref{e9} satisfies
\begin{equation}\label{L3.61}
\int_{\Omega} (n_\varepsilon+\varepsilon)^m+\int_{\Omega}|\nabla c_\varepsilon|^2
\leq C\quad\text{for~all}~ t\in(0, T_{\max ,\varepsilon}),
\end{equation}
and
\begin{equation}\label{L3.62}
\int_t^{t+\tau}\int_{\Omega}\left[(n_\varepsilon+\varepsilon)^{2m}+|\Delta c_\varepsilon|^2\right]
\leq C\quad\text{for~all}~ t\in(0, T_{\max,\varepsilon}-\tau).
\end{equation}
\end{lemma}
	
\begin{proof}
Testing the first equation in \eqref{e9} with $(n_\varepsilon+\varepsilon)^{m-1}$ and using \eqref{1.5}, Young's inequality and \eqref{e13}, one obtains for all $t\in(0, T_{\max,\varepsilon})$,
\begin{align*}
&\frac{1}{m}\frac{d}{dt}\|n_\varepsilon+\varepsilon\|_{L^{m}(\Omega)}^{m}+m(m-1) \int_{\Omega}(n_\varepsilon+\varepsilon)^{2m-3}|\nabla n_\varepsilon |^2
\\
=&(m-1)\int_{\Omega}n_\varepsilon(n_\varepsilon+\varepsilon)^{m-2}\nabla n_\varepsilon\cdot\nabla c_\varepsilon
-(m-1)\int_{\Omega}(n_\varepsilon+\varepsilon)^{m-2}n_\varepsilon\nabla n_\varepsilon \cdot\nabla \phi
\\
\le&(m-1)\int_{\Omega}(n_\varepsilon+\varepsilon)^{m-1}|\nabla c_\varepsilon||\nabla n_\varepsilon|
+(m-1)\int_{\Omega}(n_\varepsilon+\varepsilon)^{m-1}|\nabla \phi||\nabla n_\varepsilon|
\\
\le&\frac{m(m-1)}{2}\int_{\Omega}(n_\varepsilon+\varepsilon)^{2m-3}|\nabla n_\varepsilon |^2
+\frac{m-1}{m}\int_{\Omega}(n_\varepsilon+\varepsilon)|\nabla  c_\varepsilon|^2
+\frac{m-1}{m}\int_{\Omega}(n_\varepsilon+\varepsilon)|\nabla \phi |^2
\\
\le&\frac{m(m-1)}{2}\int_{\Omega}(n_\varepsilon+\varepsilon)^{2m-3}|\nabla n_\varepsilon |^2
+\int_{\Omega}(n_\varepsilon+\varepsilon)|\nabla  c_\varepsilon|^2
+C_1.
\end{align*}
Consequently, we have
\begin{equation}\label{3.61}
\frac{1}{m}\frac{d}{dt}\|n_\varepsilon+\varepsilon\|_{L^{m}(\Omega)}^{m}
+\frac{m(m-1)}2 \int_{\Omega}(n_\varepsilon+\varepsilon)^{2m-3}|\nabla n_\varepsilon |^2
\le\int_{\Omega}(n_\varepsilon+\varepsilon)|\nabla  c_\varepsilon|^2
+C_1
\end{equation}
for all $t\in(0, T_{\max,\varepsilon})$. Observe that a combination of the Gagliardo-Nirenberg inequality and \eqref{e13} gives that
\begin{equation*}
\begin{split}
&\int_{\Omega}(n_\varepsilon+\varepsilon)^{2m}
\\
=&\left\|(n_\varepsilon+\varepsilon)^\frac{2m-1}{2}\right\|_{L^{\frac{4m}{2m-1}}(\Omega)}^{\frac{4m}{2m-1}}
\\
\le&C_2\left(\left\| \nabla(n_\varepsilon+\varepsilon)^\frac{2m-1}{2}\right\|_{L^{2}(\Omega)}^2
\left\|(n_\varepsilon+\varepsilon)^\frac{2m-1}{2}\right\|^{\frac{2}{2m-1}}_{L^{\frac{2}{2m-1}}(\Omega)}
+\left\|(n_\varepsilon+\varepsilon)^\frac{2m-1}{2}\right\|_{L^{\frac{2}{2m-1}}(\Omega)}^{\frac{4m}{2m-1}}\right)
\\
\le&C_3\left\|\nabla(n_\varepsilon+\varepsilon)^\frac{2m-1}{2}\right\|^2_{L^2(\Omega)}+C_3
\\
=&\frac{(2m-1)^2C_3}{4}\int_{\Omega}(n_\varepsilon+\varepsilon)^{2m-3}|\nabla n_\varepsilon |^2+C_3
\quad\text{for~all}~ t\in(0, T_{\max,\varepsilon}),
\end{split}
\end{equation*}
so that for all $t\in(0, T_{\max,\varepsilon})$,
\begin{equation}\label{3.62}
\frac{m(m-1)}{2}\int_{\Omega}(n_\varepsilon+\varepsilon)^{2m-3}|\nabla n_\varepsilon |^2
\ge\frac{2m(m-1)}{(2m-1)^2C_3}\left(\int_{\Omega}(n_\varepsilon+\varepsilon)^{2m}-C_3\right).
\end{equation}
On the other hand, applying Young's inequality, we see that for all $t\in(0, T_{\max,\varepsilon})$,
\begin{equation} \label{3.63}
\int_{\Omega}(n_\varepsilon+\varepsilon)\left|\nabla c_\varepsilon\right|^2
\le\frac{m(m-1)}{2C_3(2m-1)^2}\int_{\Omega}(n_\varepsilon+\varepsilon)^{2m}
+C_4\int_{\Omega}\left|\nabla c_\varepsilon\right|^{\frac{4m}{2m-1}}.
\end{equation}
In addition, choosing $l_0>\frac1{m-1}$ and using the Gagliardo-Nirenberg inequality, \eqref{L3.3}, the elliptic regularity theory and Young's inequality, we get
\begin{equation} \label{3.65}
\begin{aligned}
C_4\int_{\Omega}|\nabla c_\varepsilon|^{\frac{4m}{2m-1}}
=&C_4\|\nabla c_\varepsilon\|^{\frac{4m}{2m-1}}_{L^{\frac{4m}{2m-1}}(\Omega)}
\\
\leq & C_5\|D^2 c_\varepsilon\|_{L^2(\Omega)}^{\frac{2(l_0+4m)}{(2m-1)(2+l_0)}}\|c_\varepsilon\|_{L^{l_0}(\Omega)}^{ \frac{2l_0}{2+l_0}}+C_5\|c_\varepsilon\|_{L^{l_0}(\Omega)}^{\frac{4m}{2m-1}}
\\
\le&C_6\|c_\varepsilon\|_{W^{2,2}(\Omega)}^{\frac{2(l_0+4m)}{(2m-1)(2+l_0)}}+C_6
\\
\le&C_7\|\Delta c_\varepsilon\|_{L^2(\Omega)}^{\frac{2(l_0+4m)}{(2m-1)(2+l_0)}}+C_6
\\
\le &\frac1{2m}\|\Delta c_\varepsilon\|_{L^2(\Omega)}^2+C_8
\quad\text{for~all}~ t\in(0, T_{\max,\varepsilon}),
\end{aligned}
\end{equation}
where we have employed the fact that
$$
\frac{2(l_0+4m)}{(2m-1)(2+l_0)}<2.
$$
Combining \eqref{3.61}--\eqref{3.65}, we thus arrive at
\begin{equation} \label{3.66}
\frac{1}{m}\frac{d}{dt}\|n_\varepsilon+\varepsilon\|_{L^{m}(\Omega)}^{m}
+\frac{3m(m-1)}{2C_3(2m-1)^2}\int_{\Omega}(n_\varepsilon+\varepsilon)^{2m}
\le\frac1{2m}\|\Delta c_\varepsilon\|_{L^2(\Omega)}^2+C_9
\end{equation}
with $C_9=\frac{2m(m-1)}{(2m-1)^2}+C_1+C_8$ for all $t\in(0, T_{\max,\varepsilon})$.

Next, we see from \eqref{3.52} that for all $t\in(0, T_{\max,\varepsilon})$,
\begin{equation} \label{3.67`}
\frac{1}{2}\frac{d}{dt}\int_{\Omega}|\nabla c_\varepsilon|^2
+\int_{\Omega}|\Delta c_\varepsilon|^2
+\int_{\Omega}|\nabla c_\varepsilon|^2
\le\frac14\int_{\Omega}|\Delta c_\varepsilon|^2+\int_{\Omega}(n_\varepsilon+\varepsilon)^2
+\int_{\Omega}|\nabla c_\varepsilon|^2|\nabla u_\varepsilon|.
\end{equation}
Since a combination of the Gagliardo-Nirenberg inequality, Lemma \ref{lemma3.3} and the standard elliptic regularity theory yields that
\begin{equation*} %\label{3.68`}
\begin{split}
\|\nabla c_\varepsilon\|_{L^4(\Omega)}^2
\le& C_{10}(\|D^2 c_\varepsilon\|_{L^{2}(\Omega)}+\|\nabla c_\varepsilon\|_{L^{2}(\Omega)})\|\nabla c_\varepsilon\|_{L^{2}(\Omega)}
\\
\le& C_{11}\|\Delta c_\varepsilon\|_{L^{2}(\Omega)}\|\nabla c_\varepsilon\|_{L^{2}(\Omega)}
\quad\text{for~all}~ t\in(0, T_{\max,\varepsilon}),
\end{split}
\end{equation*}
by the H\"{o}lder inequality and Young's inequality, we find that
\begin{equation} \label{3.67}
\begin{split}
\int_{\Omega}|\nabla c_\varepsilon|^2|\nabla u_\varepsilon|
\le& \|\nabla u_\varepsilon\|_{L^2(\Omega)}\|\nabla c_\varepsilon\|_{L^4(\Omega)}^2
\\
\le& C_{11}\|\nabla u_\varepsilon\|_{L^2(\Omega)}\|\Delta c_\varepsilon\|_{L^{2}(\Omega)}\|\nabla c_\varepsilon\|_{L^{2}(\Omega)}
\\
\le& \frac14\|\Delta c_\varepsilon\|_{L^2(\Omega)}^2+C_{11}^2\|\nabla u_\varepsilon\|_{L^2(\Omega)}^2
\|\nabla c_\varepsilon\|_{L^2(\Omega)}^2\quad\text{for~all}~ t\in(0, T_{\max,\varepsilon}).
\end{split}
\end{equation}
Besides, an application of Young's inequality gives
\begin{equation} \label{3.69}
2\int_{\Omega}(n_\varepsilon+\varepsilon)^2\le\frac{m^2(m-1)}{2(2m-1)^2C_3}\int_{\Omega}(n_\varepsilon+\varepsilon)^{2m}+C_{12}
\quad\text{for~all}~ t\in(0, T_{\max,\varepsilon}).
\end{equation}
Hence, collecting \eqref{3.66}--\eqref{3.69}, we derive
\begin{equation}\label{eq3.26}
\begin{aligned}
&\frac{d}{d t}\left(\|n_\varepsilon+\varepsilon\|_{L^{m}(\Omega)}^{m}+\|\nabla c_\varepsilon\|_{L^2(\Omega)}^2\right)+\frac{m^2(m-1)}{C_3(2m-1)^2}\int_{\Omega} (n_\varepsilon+\varepsilon)^{2m}+\frac{1}{2} \int_{\Omega}|\Delta c_\varepsilon|^2+2\int_{\Omega}|\nabla c_\varepsilon|^2
\\
\leq &2C_{11}^2\|\nabla u_\varepsilon\|_{L^2(\Omega)}^2\|\nabla c_\varepsilon\|_{L^2(\Omega)}^2
+C_{12}+C_9m
\\
\leq &2C_{11}^2\|\nabla u_\varepsilon\|_{L^2(\Omega)}^2\left(\|\nabla c_\varepsilon\|_{L^2(\Omega)}^2+\|n_\varepsilon+\varepsilon\|_{L^{m}(\Omega)}^{m}\right)+C_{13}
\quad\text{for~all}~ t\in(0, T_{\max,\varepsilon}),
\end{aligned}
\end{equation}
where $C_{13}=C_{12}+C_9m$.

Now, setting
$$
y_1(t)=\|n_\varepsilon(\cdot, t)+\varepsilon\|_{L^{m}(\Omega)}^{m}+\|\nabla c_\varepsilon(\cdot, t)\|_{L^2(\Omega)}^2\quad\text{for all}~t \in(0, T_{\max,\varepsilon})
$$
and
$$
\rho_1(t)=2C_{11}^2\int_{\Omega}|\nabla u_\varepsilon(\cdot, t)|^2\quad\text{for all}~t \in(0, T_{\max,\varepsilon}),
$$
it follows from \eqref{eq3.26} that
\begin{equation}\label{3.71}
y_1'(t)\leq\rho_1(t) y_1(t)+C_{13}
\quad\text{for all}~t \in(0, T_{\max,\varepsilon}).
\end{equation}
Notice that by Young's inequality, the Gagliardo-Nirenberg inequality and \eqref{e13},
\begin{equation*}
%\label{3.70}
\begin{split}
&\int_{t}^{t+\tau}\int_{\Omega}(n_\varepsilon+\varepsilon)^m
\\
=&\int_{t}^{t+\tau}\left\|(n_\varepsilon+\varepsilon)^{m-1}\right\|_{L^{\frac{m}{m-1}}(\Omega)}^{\frac{m}{m-1}}
\\
\le &C_{14}\int_{t}^{t+\tau}\left(\left\|\nabla (n_\varepsilon+\varepsilon)^{m-1}\right\|_{L^2(\Omega)}
\left\|(n_\varepsilon+\varepsilon)^{m-1}\right\|_{L^{\frac{1}{m-1}}(\Omega)}^{\frac1{m-1}}
+\left\|(n_\varepsilon+\varepsilon)^{m-1}\right\|_{L^{\frac1{m-1}}(\Omega)}^{\frac{m}{m-1}}\right)
\\
\le&C_{15}\int_{t}^{t+\tau}\left\|\nabla (n_\varepsilon+\varepsilon)^{m-1}\right\|_{L^2(\Omega)}^2+C_{15}
\quad\text{for~all}~ t\in(0, T_{\max,\varepsilon}-\tau),
\end{split}
\end{equation*}
which together with \eqref{e17} implies that
\begin{equation}\label{eq3.29}
\int_t^{t+\tau} y_1(s)ds \leq C_{16}\quad\text{for~all}~  t \in(0, T_{\max,\varepsilon}-\tau).
\end{equation}
Besides, by \eqref{L3.52},
\begin{equation}
\label{eq3.30}
\int_t^{t+\tau} \rho_1(s)ds \leq C_{17}\quad\text{for~all}~  t \in(0, T_{\max,\varepsilon}-\tau).
\end{equation}
In the following, without loss of generality, we may assume that $\tau=1$. For any
$t\in(0, T_{\max,\varepsilon})$, if $t>\tau$, then according to \eqref{eq3.29}, there exists $t_0\in(t-\tau, t)$ such that
\begin{equation*}
y_1(t_0)\leq C_{16},
\end{equation*}
so that we obtain from \eqref{3.71} and \eqref{eq3.30} that
\begin{equation}\label{eq3.31}
y_1(t) \leq y_1(t_0) e^{\int_{t_0}^t \rho_1(s) ds}+C_{13}\int_{t_0}^t e^{\int_s^t \rho_1(\xi) d\xi}ds
\leq C_{16}e^{C_{17}}+C_{13} e^{C_{17}}.
\end{equation}
While if $0<t\le\tau$, then
$$
y_1(t) \leq y_1(0) e^{\int_0^t \rho_1(s) ds}+C_{13}\int_0^t e^{\int_s^t \rho_1(\xi) d\xi}ds
\leq y_1(0)e^{C_{17}}+C_{13} e^{C_{17}}.
$$
This together with \eqref{eq3.31} proves \eqref{L3.61}. Furthermore, integrating \eqref{eq3.26} over time, combined with \eqref{L3.61} and \eqref{eq3.30}, gives \eqref{L3.62}. The proof is complete.
\end{proof}

An application of Lemma \ref{lemma3.6} yields a uniform bound on $\|\nabla u_\varepsilon\|_{L^2(\Omega)}$ with respect to $\varepsilon$ and $t$.

\begin{lemma}
\label{lemma3.7}
Assume that the conditions \eqref{1.5}--\eqref{1.6} hold. If $m>\frac{3}{2}$, then the solution of \eqref{e9} satisfies
\begin{equation}\label{L3.7}
\int_{\Omega}|\nabla u_\varepsilon|^2\leq C
\quad\text{for~all}~ t\in(0, T_{\max,\varepsilon}).
\end{equation}
\end{lemma}	

\begin{proof}
We first establish a uniform estimate on $\int_{t}^{t+\tau}\int_{\Omega}(n_\varepsilon+\varepsilon)^{2m-2}|\nabla n_\varepsilon|^2$. To this end, using $(n_\varepsilon+\varepsilon)^{m}$ as the test function in the first equation of \eqref{e9}, and employing Young's inequality, we have
\begin{equation} \label{3.75}
\begin{split}	
&\frac{1}{m+1}\frac{d}{dt}\|n_\varepsilon+\varepsilon\|_{L^{m+1}(\Omega)}^{m+1}
+m^2\int_{\Omega}(n_\varepsilon+\varepsilon)^{2m-2}|\nabla n_\varepsilon |^2
\\
\le&m\int_{\Omega}(n_\varepsilon+\varepsilon)^{m}|\nabla c_\varepsilon||\nabla n_\varepsilon|
+m\int_{\Omega}(n_\varepsilon+\varepsilon)^{m}|\nabla \phi||\nabla n_\varepsilon|
\\
\le&\frac{m^2}{2}\int_{\Omega}(n_\varepsilon+\varepsilon)^{2m-2}|\nabla n_\varepsilon |^2
+\int_{\Omega}(n_\varepsilon+\varepsilon)^2|\nabla  c_\varepsilon|^2
+\int_{\Omega}(n_\varepsilon+\varepsilon)^2|\nabla \phi |^2
\end{split}
\end{equation}
for all $t\in(0, T_{\max,\varepsilon})$. Since the Gagliardo-Nirenberg inequality together with \eqref{e13} implies that
\begin{equation*}
\begin{split}
\int_{\Omega}(n_\varepsilon+\varepsilon)^{2m+1}
=&\|(n_\varepsilon+\varepsilon)^m\|^{\frac{2m+1}{m}}_{L^{\frac{2m+1}{m}}(\Omega)}
\\
\le& C_1\left(\|\nabla (n_\varepsilon+\varepsilon)^m\|^2_{L^2(\Omega)}
\|(n_\varepsilon+\varepsilon)^m\|^{\frac{1}{m}}_{L^{\frac{1}{m}}(\Omega)}
+\|(n_\varepsilon+\varepsilon)^m\|^{\frac{2m+1}{m}}_{L^{\frac{1}{m}}(\Omega)}\right)
\\
\le& C_2 \left(\|\nabla (n_\varepsilon+\varepsilon)^m\|^2_{L^2(\Omega)}+1\right)
\quad\text{for all}~t \in(0, T_{\max,\varepsilon}),
\end{split}
\end{equation*}
we apply Young's inequality to derive that for all $t\in(0,T_{\max,\varepsilon})$,
\begin{equation*}
\begin{split}
\int_{\Omega}(n_\varepsilon+\varepsilon)^2|\nabla c_\varepsilon|^2
\le& \frac{1}{4C_2}\int_{\Omega}(n_\varepsilon+\varepsilon)^{2m+1}
+(4C_2)^{\frac2{2m-1}}\int_{\Omega}|\nabla c_\varepsilon|^{\frac{4m+2}{2m-1}}
\\
\le&\frac{1}{4}\|\nabla (n_\varepsilon+\varepsilon)^m\|^2_{L^2(\Omega)}
+(4C_2)^{\frac2{2m-1}}\int_{\Omega}|\nabla c_\varepsilon|^{\frac{4m+2}{2m-1}}
+\frac{1}{4},
\end{split}
\end{equation*}
which, combined with the fact that
\begin{equation*}%\label{3.77}
\begin{aligned}
(4C_2)^{\frac2{2m-1}}\int_{\Omega}|\nabla c_\varepsilon|^{\frac{4m+2}{2m-1}}
\le& C_3\left(\|D^2 c_\varepsilon\|_{L^2(\Omega)}^{\frac{4}{2m-1}}
\|\nabla c_\varepsilon\|^2_{L^2(\Omega)}
+\|\nabla c_\varepsilon\|^{\frac{4m+2}{2m-1}}_{L^2(\Omega)}\right)
\\
\le&C_4\left(\|\Delta c_\varepsilon\|_{L^2(\Omega)}^{\frac{4}{2m-1}}
+1\right)
\\
\le& \|\Delta c_\varepsilon\|_{L^2(\Omega)}^{2}+C_5\quad\text{for all}~t \in(0, T_{\max,\varepsilon})
\end{aligned}
\end{equation*}
because of \eqref{L3.61} and $m>\frac32$, further shows that
\begin{equation} \label{3.76}
\int_{\Omega}(n_\varepsilon+\varepsilon)^2|\nabla c_\varepsilon|^2
\le\frac{1}{4}\|\nabla (n_\varepsilon+\varepsilon)^m\|^2_{L^2(\Omega)}
+\|\Delta c_\varepsilon\|_{L^2(\Omega)}^{2}+C_6
\quad\text{for all}~t \in(0, T_{\max,\varepsilon})
\end{equation}
with $C_6=C_5+\frac{1}{4}$. Additionally, by Young's inequality and the assumption \eqref{1.5},
\begin{equation}
\label{eq3.32}
\int_{\Omega}(n_\varepsilon+\varepsilon)^2|\nabla \phi |^2\le\int_{\Omega}(n_\varepsilon+\varepsilon)^{2m}
+\|\nabla\phi\|_{L^\infty(\Omega)}^{\frac{2m}{m-1}}|\Omega|,
\end{equation}
where $|\Omega|$ denotes the measure of the domain $\Omega$.
Collecting \eqref{3.75}--\eqref{eq3.32}, we thus obtain
\begin{equation} \label{3.78}
\frac{1}{m+1}\frac{d}{dt}\|n_\varepsilon+\varepsilon\|_{L^{m+1}(\Omega)}^{m+1}
+\frac{m^2}{4}\int_{\Omega}(n_\varepsilon+\varepsilon)^{2m-2}|\nabla n_\varepsilon |^2
\le\int_{\Omega}(n_\varepsilon+\varepsilon)^{2m}+\int_{\Omega}|\Delta c_\varepsilon|^2+C_7
\end{equation}
for all $t \in(0, T_{\max,\varepsilon})$ with $C_7=C_6+\|\nabla\phi\|_{L^\infty(\Omega)}^{\frac{2m}{m-1}}|\Omega|$.
Consequently, applying Lemma \ref{lemma2.2} together with \eqref{L3.62}, we find
\begin{equation}\label{3.79}
\int_{\Omega}(n_\varepsilon+\varepsilon)^{m+1}\le C_8
\quad\text{for all}~t \in(0, T_{\max,\varepsilon});
\end{equation}
furthermore, integrating \eqref{3.78} over time yields that
\begin{equation} \label{1}
\int_{t}^{t+\tau}\int_{\Omega}(n_\varepsilon+\varepsilon)^{2m-2}|\nabla n_\varepsilon|^2\le C_9
\quad\text{for all}~t \in(0, T_{\max,\varepsilon}-\tau).
\end{equation}

Next, we obtain a differential inequality for $\int_\Omega|\nabla u_\varepsilon|^2$. Applying the Helmholtz projection $\mathcal{P}$ to the third equation in \eqref{e9} yields that
\begin{equation}\label{3.80}
u_{\varepsilon t}+\mathcal{A}u_\varepsilon=\mathcal{P}\left[-\kappa( Y_{\varepsilon}u_\varepsilon\cdot \nabla) u_\varepsilon-n_\varepsilon\nabla \phi +n_\varepsilon\nabla c_\varepsilon\right]
\quad \text { for all }~t\in(0, T_{\max , \varepsilon}).
\end{equation}
Testing \eqref{3.80} with $\mathcal{A}u_\varepsilon$, and using the facts that $\mathcal{A}$ is self-adjoint and that $\|\mathcal{P}f\|_{L^2(\Omega)}\le\|f\|_{L^2(\Omega)}$ for $f\in L^2(\Omega;\mathbb{R}^2)$, we then get for all $t\in(0, T_{\max , \varepsilon})$,
\begin{equation*}
\begin{split}
& \frac{1}{2} \frac{d}{dt}\left\|\mathcal{A}^{\frac{1}{2}} u_\varepsilon\right\|_{L^2(\Omega)}^2+\int_{\Omega}|\mathcal{A}u_\varepsilon|^2
\\
=&\int_{\Omega}\mathcal{P}( -\kappa( Y_{\varepsilon}u_\varepsilon\cdot \nabla) u_\varepsilon)\cdot \mathcal{A}u_\varepsilon +\int_{\Omega}\mathcal{P}( -n_\varepsilon\nabla \phi)\cdot\mathcal{A}u_\varepsilon+\int_{\Omega}\mathcal{P}(n_\varepsilon\nabla c_\varepsilon)\cdot\mathcal{A}u_\varepsilon
\\
\leq &\frac{1}{2} \int_{\Omega}|\mathcal{A}u_\varepsilon|^2+\frac32\kappa^2 \int_{\Omega}|( Y_{\varepsilon}u_\varepsilon\cdot \nabla) u_\varepsilon|^2
+\frac32\|\nabla \phi\|_{L^{\infty}(\Omega)}^2 \int_{\Omega} n_\varepsilon^2
+\frac32\int_{\Omega}n_\varepsilon^2| \nabla c_\varepsilon|^2.
\end{split}
\end{equation*}
By \eqref{1.5}, \eqref{3.76} and \eqref{3.79}, we further derive
\begin{equation}\label{3.81}
\begin{split}
& \frac{1}{2} \frac{d}{dt}\left\|\mathcal{A}^{\frac{1}{2}} u_\varepsilon\right\|_{L^2(\Omega)}^2+\int_{\Omega}|\mathcal{A}u_\varepsilon|^2
\\
\leq &\frac{1}{2} \int_{\Omega}|\mathcal{A}u_\varepsilon|^2+\frac32\kappa^2 \int_{\Omega}|( Y_{\varepsilon}u_\varepsilon\cdot \nabla) u_\varepsilon|^2
+\frac32\int_{\Omega}(n_\varepsilon+\varepsilon)^2| \nabla c_\varepsilon|^2+C_{10}
\\
\leq &\frac{1}{2} \int_{\Omega}|\mathcal{A}u_\varepsilon|^2+\frac32\kappa^2 \int_{\Omega}|( Y_{\varepsilon}u_\varepsilon\cdot \nabla) u_\varepsilon|^2
+\frac{3}{8}\| \nabla(n_\varepsilon+\varepsilon)^m\|^2_{L^2(\Omega)}
+\frac{3}{2}\|\Delta c_\varepsilon\|^2_{L^2(\Omega)}+C_{10}+\frac{3}{2}C_6
\end{split}
\end{equation}
for all $t\in(0, T_{\max , \varepsilon})$.
In addition, with the help of H\"{o}lder's inequality, the Gagliardo-Nirenberg inequality
and the elliptic regularity theory, one has
\begin{equation*}
\begin{split}
&\frac32\kappa^2 \int_{\Omega}|( Y_{\varepsilon}u_\varepsilon\cdot \nabla) u_\varepsilon|^2
\\
\leq& \frac{3}{2}\kappa^2\|Y_\varepsilon u_\varepsilon\|^2_{L^4(\Omega)}\|\nabla u_\varepsilon\|^2_{L^4(\Omega)}
\\
\leq& \frac{3}{2}\kappa^2C_{11}\left[\|\nabla Y_\varepsilon u_\varepsilon\|_{L^2(\Omega)} \| Y_\varepsilon u_\varepsilon\|_{L^2(\Omega)}\right]
\left[\|\mathcal{A}u_\varepsilon\|_{L^2(\Omega)}\|\nabla u_\varepsilon\|_{L^2(\Omega)}\right]
\quad \text{for all} ~t \in(0, T_{\max , \varepsilon}),
\end{split}
\end{equation*}
which, combined with the properties that $\mathcal{A}^{\frac{1}{2}}$ commutes with $Y_\varepsilon$ on $D(\mathcal{A}^{\frac{1}{2}})$ and $\|Y_\varepsilon u_\varepsilon\|_{L^2(\Omega)}\le\|u_\varepsilon\|_{L^2(\Omega)}$, implies that
\begin{equation} \label{3.82}
\begin{split}
&\frac32\kappa^2 \int_{\Omega}|( Y_{\varepsilon}u_\varepsilon\cdot \nabla) u_\varepsilon|^2
\\
\leq&\frac{3}{2}\kappa^2C_{11}\left[\|\nabla u_\varepsilon\|_{L^2(\Omega)} \| u_\varepsilon\|_{L^2(\Omega)}\right]
\left[\|\mathcal{A}u_\varepsilon\|_{L^2(\Omega)}\|\nabla u_\varepsilon\|_{L^2(\Omega)}\right]
\\			
\leq& \frac{1}{4}\|\mathcal{A}u_\varepsilon\|_{L^2(\Omega)}^2+C_{12}\|\nabla u_\varepsilon\|_{L^2(\Omega)}^4
\quad \text{for all} ~t \in(0, T_{\max , \varepsilon}),
\end{split}
\end{equation}
where we have also used \eqref{L3.51}.
Thus, by \eqref{3.81}, \eqref{3.82} and the identity $\left\|\mathcal{A}^{\frac{1}{2}} u_\varepsilon\right\|_{L^2(\Omega)}^2=\|\nabla u_\varepsilon\|^2_{L^2(\Omega)}$, we arrive at
\begin{equation}\label{pppp}
\begin{split}
\frac{d}{dt}\|\nabla u_\varepsilon\|^2_{L^2(\Omega)}
\leq&\left(2C_{12}\|\nabla u_\varepsilon\|^2_{L^2(\Omega)}\right)\|\nabla u_\varepsilon\|^2_{L^2(\Omega)}
\\
&+\left[\frac{3}{4}\| \nabla(n_\varepsilon+\varepsilon)^m\|^2_{L^2(\Omega)}
+3\int_\Omega|\Delta c_\varepsilon|^2+C_{13}\right]\quad \text{for all} ~t \in(0, T_{\max , \varepsilon}),
\end{split}
\end{equation}
where $C_{13}=2C_{10}+3C_6$.

Now, if we denote
\begin{equation*}
y_2(t)=\int_{\Omega}|\nabla u_\varepsilon(\cdot,t)|^2,
\end{equation*}
\begin{equation*}
\rho_2(t)=2C_{12}\int_{\Omega}|\nabla u_\varepsilon(\cdot,t)|^2
\end{equation*}
and
\begin{equation*}
k(t)=\frac{3}{4}\| \nabla(n_\varepsilon+\varepsilon)^m\|^2_{L^2(\Omega)}
+3\int_\Omega|\Delta c_\varepsilon|^2+C_{13},
\end{equation*}
then \eqref{pppp} can be rewritten as
\begin{equation*}
y_2'(t)\leq \rho_2(t)y_2(t)+k(t)
\quad\text{for all}~t \in(0, T_{\max,\varepsilon}).
\end{equation*}
Applying an argument analogous to that for \eqref{3.71}, along with \eqref{L3.52}, \eqref{L3.62} and \eqref{1}, we obtain
\eqref{L3.7}. This completes the proof of the lemma.
\end{proof}

We end this section by establishing a uniform estimate for arbitrarily high Lebesgue norms of $n_\varepsilon$. To this end, in addition to the above lemmas, we need the uniform bound of $\|\nabla c_\varepsilon(\cdot,t)\|_{L^{2m}(\Omega)}$, whose proof relies on the previously derived uniform $L^2(\Omega)$-bound of $\nabla c_\varepsilon$; see Lemma \ref{lemma3.8} below. Since the proof of Lemma \ref{lemma3.8} follows the same argument as that of Lemma 3.6 in \cite{32}, we omit the details here.

\begin{lemma} \label{lemma3.8}
Assume that \eqref{1.5}--\eqref{1.6} hold. Let $m>\frac{3}{2}$. Then the solution of \eqref{e9} satisfies
\begin{equation} \label{L3.8}
\|\nabla c_\varepsilon(\cdot,t)\|_{L^{2m}(\Omega)}\le C
\quad\text{for all}~t \in(0, T_{\max,\varepsilon}).
\end{equation}
\end{lemma}

\begin{lemma} \label{lemma3.9}
Let the assumptions \eqref{1.5}--\eqref{1.6} be satisfied and $m>\frac{3}{2}$. Then for any $p>1$, there exists a positive constant $C(p)$, depending on $p$ but independent of $\varepsilon$, such that the solution of \eqref{e9} satisfies
\begin{equation} \label{L3.9}
\|n_\varepsilon(\cdot,t)\|_{L^p(\Omega)}\le C(p)
\quad\text{for all}~t \in(0, T_{\max,\varepsilon}).
\end{equation}
\end{lemma}

\begin{proof}
Take $p>\max\left\{1,m-\frac{1}{m}\right\}$. Then testing the first equation in \eqref{e9} with $(n_\varepsilon+\varepsilon)^{p-1}$ and employing Young's inequality together with the fourth equation in \eqref{e9}, we obtain
\begin{equation*}
\begin{split}
&\frac{1}{p}\frac{d}{dt}\|n_\varepsilon+\varepsilon\|_{L^{p}(\Omega)}^{p}+m(p-1) \int_{\Omega}(n_\varepsilon+\varepsilon)^{m+p-3}|\nabla n_\varepsilon |^2
\\
\le&(p-1)\int_{\Omega}(n_\varepsilon+\varepsilon)^{p-1}|\nabla c_\varepsilon||\nabla n_\varepsilon|+(p-1)\int_{\Omega}(n_\varepsilon+\varepsilon)^{p-1}|\nabla \phi||\nabla n_\varepsilon|
\\
\le&\frac{m(p-1)}{2}\int_{\Omega}(n_\varepsilon+\varepsilon)^{m+p-3}|\nabla n_\varepsilon |^2+\frac{p-1}{m}\int_{\Omega}(n_\varepsilon+\varepsilon)^{p-m+1}|\nabla  c_\varepsilon|^2
\\
&+\frac{p-1}{m}\int_{\Omega}(n_\varepsilon+\varepsilon)^{p-m+1}|\nabla \phi|^2
\quad\text{for all}~t \in(0, T_{\max,\varepsilon}).
\end{split}
\end{equation*}
Using H\"{o}lder's inequality, \eqref{1.5} and \eqref{L3.8}, we further get
\begin{equation} \label{3.110}
\begin{split}
&\frac{1}{p}\frac{d}{dt}\|n_\varepsilon+\varepsilon\|_{L^{p}(\Omega)}^{p}+
\frac{m(p-1)}{2}\int_{\Omega}(n_\varepsilon+\varepsilon)^{m+p-3}|\nabla n_\varepsilon |^2
\\
\le&\frac{p-1}{m}\int_{\Omega}(n_\varepsilon+\varepsilon)^{p-m+1}|\nabla  c_\varepsilon|^2+\frac{p-1}{m}\|\nabla \phi \|^2_{L^\infty(\Omega)}\int_{\Omega}(n_\varepsilon+\varepsilon)^{p-m+1}
\\
\le&\frac{p-1}{m}\left(\int_{\Omega}(n_\varepsilon+\varepsilon)^{\frac{m(p+1-m)}{m-1}}\right)^{\frac{m-1}{m}}
\left(\int_{\Omega}|\nabla c_\varepsilon|^{2m}\right)^{\frac1m}
+C_1\left(\int_{\Omega}(n_\varepsilon+\varepsilon)^{\frac{m(p+1-m)}{m-1}}\right)^{\frac{m-1}{m}}
\\
\le&C_2\left(\int_{\Omega}(n_\varepsilon+\varepsilon)^{\frac{m(p+1-m)}{m-1}}\right)^{\frac{m-1}{m}}
\quad\text{for all}~t \in(0, T_{\max,\varepsilon}).
\end{split}
\end{equation}
Notice that the choice of $p$ and the fact that $0<\frac{2(mp-m^2+1)}{m(p+m-1)}<2$ allow us to apply the Gagliardo-Nirenberg inequality, Young's inequality and \eqref{e13} to derive
\begin{equation} \label{3.111}
\begin{split}
&C_2\left(\int_{\Omega}(n_\varepsilon+\varepsilon)^{\frac{m(p+1-m)}{m-1}}\right)^{\frac{m-1}{m}}
\\
=&C_2\left\|(n_\varepsilon+\varepsilon)^\frac{p+m-1}{2}\right\|^{\frac{2(p-m+1)}{m+p-1}}_{L^{\frac{2m(p-m+1)}{(m-1)(m+p-1)}}(\Omega)}
\\
\le& C_3\left\|\nabla (n_\varepsilon+\varepsilon)^\frac{p+m-1}{2}\right\|_{L^2(\Omega)}^{\frac{2(mp-m^2+1)}{m(m+p-1)}}
\left\|(n_\varepsilon+\varepsilon)^\frac{p+m-1}{2}\right\|^{\frac{2(m-1)}{m(m+p-1)}}_{L^{\frac{2}{p+m-1}}(\Omega)}
\\
&+C_3\left\|(n_\varepsilon+\varepsilon)^\frac{p+m-1}{2}\right\|_{L^{\frac{2}{p+m-1}}(\Omega)}^{\frac{2(p-m+1)}{m+p-1}}
 \\
\le&C_4\left(\left\|\nabla (n_\varepsilon+\varepsilon)^\frac{p+m-1}{2}\right\|_{L^2(\Omega)}^{\frac{2(mp-m^2+1)}{m(m+p-1)}}+1\right)
\\
\le&\frac{m(p-1)}{4}\int_{\Omega}(n_\varepsilon+\varepsilon)^{m+p-3}\left|\nabla n_\varepsilon\right|^2+C_5
\quad\text{for all}~t \in(0, T_{\max,\varepsilon}).
\end{split}
\end{equation}
Substituting \eqref{3.111} into \eqref{3.110}, we thus arrive at
\begin{equation}\label{eq3.5}
\begin{split}
\frac{1}{p}\frac{d}{dt}\|n_\varepsilon+\varepsilon\|_{L^{p}(\Omega)}^{p}+
\frac{m(p-1)}{4}\int_{\Omega}(n_\varepsilon+\varepsilon)^{m+p-3}|\nabla n_\varepsilon |^2
\le C_5
\quad\text{for all}~t \in(0, T_{\max,\varepsilon}).
\end{split}
\end{equation}
In addition, similarly to \eqref{3.111}, we know that
$$
\int_\Omega(n_\varepsilon+\varepsilon)^p=
\left\|(n_\varepsilon+\varepsilon)^\frac{p+m-1}{2}\right\|^{\frac{2p}{m+p-1}}_{L^{\frac{2p}{m+p-1}}(\Omega)}
\le\frac{m(p-1)}{4}\int_{\Omega}(n_\varepsilon+\varepsilon)^{m+p-3}|\nabla n_\varepsilon |^2+C_6
$$
for all $t \in(0, T_{\max,\varepsilon})$.
Hence, applying Lemma \ref{lemma2.2} yields \eqref{L3.9}. The proof is complete.
\end{proof}

\section{Global solvability of the regularized problems}
\label{ss4}

In this section, we first apply the uniform boundedness estimates for solutions to the regularized problem \eqref{e9}, which were established in the last section, together with parabolic regularity theory, to derive the global solvability of the regularized problem. Then we proceed to obtain some higher-order regularity of solutions to the regularized problem.
Similarly, throughout this section, all the constants $C$, $C_i$ below will denote positive constants independent of $\varepsilon$, which may differ from line to line.

\begin{lemma}\label{lemma4.1}
Let the conditions \eqref{1.5}--\eqref{1.6} be satisfied. Assume that $m>\frac{3}{2}$. Then the solution to the problem \eqref{e9} fulfills
\begin{align*}
\|n_\varepsilon(\cdot, t)\|_{L^{\infty}(\Omega)} &\leq C\quad{\rm for~all}~t \in(0, T_{\max, \varepsilon}),
\\
\|c_\varepsilon(\cdot, t)\|_{W^{1, \infty}(\Omega)} &\leq C\quad{\rm for~all}~t \in(0, T_{\max, \varepsilon}),
\\
\|u_\varepsilon(\cdot, t)\|_{L^{\infty}(\Omega)} &\leq C\quad{\rm for~all}~t \in(0, T_{\max, \varepsilon}),
\end{align*}
as well as
\begin{equation*}
\|\mathcal{A}^\gamma u_\varepsilon(\cdot, t)\|_{L^2(\Omega)} \leq C\quad{\rm for~all}~t \in(0, T_{\max, \varepsilon}),
\end{equation*}
where $\gamma$ is given as in \eqref{1.6}. %Moreover, for any $p>1$, there exists $C(p)>0$ such that
%%\begin{equation*}
%\|\nabla u_\varepsilon(\cdot,t)\|_{L^p(\Omega)}\leq C(p)\quad{\rm for~all}~t \in(0, T_{\max, \varepsilon}).
%\end{equation*}
\end{lemma}
 	
\begin{proof}
For convenience, we divide the proof into three steps.

\textbf{Step 1. The boundedness of $\left\|\mathcal{A}^\gamma u_{\varepsilon}(\cdot, t)\right\|_{L^2(\Omega)}$ and $\|u_{\varepsilon}(\cdot, t)\|_{L^{\infty}(\Omega)}$ for all $t \in(0, T_{\max , \varepsilon})$.}

Denote
$$
h_\varepsilon(x,t)=\mathcal{P}[-\kappa( Y_{\varepsilon}u_\varepsilon\cdot\nabla) u_\varepsilon-n_\varepsilon\nabla\phi+n_\varepsilon\nabla c_\varepsilon].
$$
Then it follows from the third equation in \eqref{e9} that
\begin{equation*}%\label{e4.17}
u_\varepsilon(\cdot,t)=e^{-t\mathcal{A}}u_0+\int_{0}^{t}e^{-(t-s)\mathcal{A}}h_\varepsilon(\cdot,s)
ds\quad{\rm for~all}~t \in(0, T_{\max, \varepsilon}).
\end{equation*}
Using the smoothing properties of the Stokes semigroup further yields that
\begin{equation} \label{4.7}
\begin{split}
\left\|\mathcal{A}^\gamma u_\varepsilon(\cdot, t)\right\|_{L^2(\Omega)}
\le&\left\|\mathcal{A}^\gamma e^{-t\mathcal{A}}u_0\right\|_{L^2(\Omega)}+\int^t_0\left\|\mathcal{A}^\gamma e^{-(t-s)\mathcal{A}}h_\varepsilon(\cdot,s)\right\|_{L^2(\Omega)}ds
\\
\le& \left\|\mathcal{A}^\gamma u_0\right\|_{L^2(\Omega)}+C_{1}\int_0^t(t-s)^{-\gamma-\frac22(\frac1{p_0}-\frac12)}e^{-\lambda(t-s)}
\|h_\varepsilon(\cdot,s)\|_{L^{p_0}(\Omega)}ds
\\
\le& C_2+C_{1}\int_0^t(t-s)^{-\gamma-\frac1{p_0}+\frac12}e^{-\lambda(t-s)}
\|h_\varepsilon(\cdot,s)\|_{L^{p_0}(\Omega)}ds
\end{split}
\end{equation}
for all $t \in(0, T_{\max , \varepsilon})$, where $\lambda>0$ and $p_0 \in (1,2)$ is chosen to satisfy $p_0 > \frac{2}{3-2\gamma}$.
Meanwhile, by H\"{o}lder's inequality, the continuity of $\mathcal{P}$ in $L^p(\Omega;\mathbb{R}^2)$ (see \cite{38}), the Sobolev imbedding theorem, \eqref{1.5}, \eqref{L3.7}, \eqref{L3.8} and \eqref{L3.9}, we find that
\begin{equation} \label{4.8}
\begin{split}
&\|h_\varepsilon(\cdot,t)\|_{L^{p_0}(\Omega)}
\\
\le& C_3\|(Y_\varepsilon u_\varepsilon\cdot\nabla)u_\varepsilon(\cdot,t)\|_{L^{p_0}(\Omega)}
+C_3\|n_\varepsilon(\cdot,t)\|_{L^{p_0}(\Omega)}
+C_3\|n_\varepsilon\nabla c_\varepsilon(\cdot,t)\|_{L^{p_0}(\Omega)}
\\
\le& C_3\|Y_\varepsilon u_\varepsilon(\cdot,t)\|_{L^{\frac{2p_0}{2-p_0}}(\Omega)}\|\nabla u_\varepsilon(\cdot,t)\|_{L^2(\Omega)}
+C_3\|\nabla c_\varepsilon\|_{L^{2m}(\Omega)}\|n_\varepsilon\|_{L^{\frac{2mp_0}{2m-p_0}}(\Omega)}
+C_4
\\
\le& C_{4}\|\nabla Y_\varepsilon u_\varepsilon(\cdot,t)\|_{L^2(\Omega)}\|\nabla u_\varepsilon(\cdot,t)\|_{L^2(\Omega)}+C_{5}
\\
\le& C_{6}\quad \text{for all}~t \in(0, T_{\max , \varepsilon}),
\end{split}
\end{equation}
where we have also employed the fact that $\|\nabla Y_\varepsilon u_\varepsilon(\cdot,t)\|_{L^2(\Omega)}\le\|\nabla u_\varepsilon(\cdot,t)\|_{L^2(\Omega)}$.
Thus, substituting \eqref{4.8} into \eqref{4.7}, we get
\begin{equation} \label{4.9}
\left\|\mathcal{A}^\gamma u_\varepsilon(\cdot, t)\right\|_{L^2(\Omega)}
\le C_2+C_{1}C_6\int_0^t(t-s)^{-\gamma-\frac1{p_0}+\frac12}e^{-\lambda(t-s)}ds\le C_7
\quad \text{for all}~t \in(0, T_{\max , \varepsilon}).
\end{equation}
Since $\gamma>\frac12$, \eqref{4.9} together with the continuous embedding $D(\mathcal{A}^{\gamma})\hookrightarrow L^\infty(\Omega)$ implies that
\begin{equation} \label{4.10}
\|u_\varepsilon(\cdot,t)\|_{L^\infty(\Omega)}\le C_8
\quad{\rm for~all}~t \in(0, T_{\max, \varepsilon}).
\end{equation}

%\textbf{Step 2. Given $p>1$, the boundedness of $\|\nabla u_{\varepsilon}(\cdot, t)\|_{L^p(\Omega)}$ for all $t\in(0,T_{\max,\varepsilon})$.}

%Take $\gamma \in(\frac{1}{2}, 1)$ such that $\gamma >1-\frac{1}{p}$. Then the embedding  $D(\mathcal{A}^\gamma) \hookrightarrow W^{1, p}(\Omega; \mathbb{R}^2)$ (see \cite{D-B(1981)}), combined with \eqref{4.9}, gives
%%
%\begin{equation}
%\|\nabla u_\varepsilon(\cdot,t)\|_{L^p(\Omega)}\leq C(p)
%\quad{\rm for~all}~t \in(0, T_{\max, \varepsilon}).
%\end{equation}

\textbf{Step 2. The boundedness of $\|c_{\varepsilon}(\cdot, t)\|_{W^{1,\infty}(\Omega)}$
for all $t \in(0, T_{\max , \varepsilon})$.}

First, in view of \eqref{L3.3} and \eqref{L3.8}, the Sobolev embedding theorem implies that
\begin{equation} \label{4.12}
\|c_\varepsilon(\cdot,t)\|_{L^\infty(\Omega)}\le C_9
\quad{\rm for~all}~t \in(0, T_{\max, \varepsilon}).
\end{equation}
Next, solving the second equation in \eqref{e9} by the variation-of-constants formula yields that
$$
c_\varepsilon(\cdot,t) =e^{t(\Delta -1)}c_0+\int_0^t{e^{(t-s)(\Delta-1)}n_\varepsilon(\cdot,s)}ds
-\int_0^t{e^{(t-s)(\Delta-1)}(u_\varepsilon\cdot\nabla c_\varepsilon)(\cdot,s)}ds
$$
for all $t\in(0, T_{\max, \varepsilon})$.
Consequently, applying the the properties of the Neumann heat semigroup $(e^{t\Delta})_{t\ge0}$ (see Lemma 1.3 in \cite{M(10)}) together with \eqref{1.6}, \eqref{L3.8}, \eqref{L3.9} and \eqref{4.10}, we have
\begin{equation}  \label{4.13}
\begin{split}
&\|\nabla c_\varepsilon(\cdot, t)\|_{L^{\infty}(\Omega)}
\\
\leq
&\left\|\nabla e^{t(\Delta-1)} c_0\right\|_{L^{\infty}(\Omega)}+\int_0^t \left\| \nabla e^{(t-s)(\Delta-1)}n_\varepsilon(\cdot, s)\right\|_{L^{\infty}(\Omega)}ds
\\
&+\int_0^t\left\|\nabla e^{(t-s)(\Delta-1)}(u_\varepsilon\cdot\nabla c_\varepsilon)(\cdot, s)\right\|_{L^{\infty}(\Omega)}ds
\\
\leq
& C_{10}\|\nabla c_0\|_{L^{\infty}(\Omega)}
+C_{10}\int_0^t\left[1+(t-s)^{-\frac12-\frac1{2m}}\right]
e^{-(\lambda_1+1)(t-s)}\|n_\varepsilon(\cdot, s)\|_{L^{2m}(\Omega)}ds
\\
&+C_{10}\int_0^t\left[1+(t-s)^{-\frac12-\frac1{2m}}\right]e^{-(\lambda_1+1)(t-s)}
\|(u_\varepsilon\cdot\nabla c_\varepsilon)(\cdot, s)\|_{L^{2m}(\Omega)}ds
\\
\leq
&C_{11}+C_{10}\int_0^t\left[1+(t-s)^{-\frac12-\frac1{2m}}\right]e^{-(\lambda_1+1)(t-s)}
\|u_\varepsilon(\cdot, s)\|_{L^\infty(\Omega)}\|\nabla c_\varepsilon(\cdot, s)\|_{L^{2m}(\Omega)}ds
\\
\leq&C_{12}
\quad \text{for all }~t\in (0,T_{\max,\varepsilon}),
\end{split}
\end{equation}
where $\lambda_1>0$ is the first eigenvalue of $-\Delta$ in $\Omega$ under Neumann boundary conditions.
Combining \eqref{4.12} and \eqref{4.13}, we obtain
\begin{equation} \label{4.14}
\|c_\varepsilon(\cdot, t)\|_{W^{1, \infty}(\Omega)} \leq C_{13}
\quad{\rm for~all}~t \in(0, T_{\max, \varepsilon})
\end{equation}
with $C_{13}=C_9+C_{12}$.

\textbf{Step 3. The boundedness of $\|n_{\varepsilon}(\cdot, t)\|_{L^{\infty}(\Omega)}$ for all $t \in(0, T_{\max , \varepsilon})$.}

Using Lemma
A.1 in \cite{39}, whose hypotheses are verified by Lemma \ref{lemma3.9}, the conditions \eqref{1.5}, \eqref{1.6} and the estimates \eqref{4.10}, \eqref{4.13}, we obtain
\begin{equation} \label{eq4.6}
\|n_\varepsilon(\cdot, t)\|_{L^{\infty}(\Omega)} \leq C_{14}
\quad{\rm for~all}~t \in(0, T_{\max, \varepsilon}).
\end{equation}
The proof is complete.
\end{proof}

Lemma \ref{lemma4.1} together with \eqref{e11} immediately shows that $T_{\max,\varepsilon}=\infty$, namely, the regularized problem \eqref{e9} allows a global bounded solution.

\begin{lemma} \label{lemma4.2}
Assume that the conditions \eqref{1.5}--\eqref{1.6} are fulfilled and $m>\frac{3}{2}$. Let $(n_\varepsilon,c_\varepsilon,u_\varepsilon,P_\varepsilon)$ be a classical solution to the problem \eqref{e9} on $[0,T_{\max,\varepsilon})$ ensured by Lemma \ref{lemma2.1}. Then the solution exists globally in time, i.e., $T_{\max,\varepsilon}=\infty$, and satisfies
$$
\|n_\varepsilon(\cdot, t)\|_{L^{\infty}(\Omega)} \leq C\quad{\rm for~all}~t \in(0, \infty),
$$
$$
\|c_\varepsilon(\cdot, t)\|_{W^{1, \infty}(\Omega)} \leq C\quad{\rm for~all}~t \in(0, \infty)
$$
and
\begin{equation*}
\|u_\varepsilon(\cdot, t)\|_{L^{\infty}(\Omega)} \leq C\quad{\rm for~all}~t \in(0, \infty)
\end{equation*}
as well as
\begin{equation*}
\|\mathcal{A}^\gamma u_\varepsilon(\cdot, t)\|_{L^2(\Omega)} \leq  C\quad{\rm for~all}~t \in(0, \infty).
\end{equation*}
%%
%Moreover, for any $p>1$, there exists $C(p)>0$, independent of $\varepsilon$, such that
%%
%\begin{equation*}
%\|\nabla u_\varepsilon(\cdot,t)\|_{L^p(\Omega)}\leq C(p)\quad{\rm for~all}~t \in(0, \infty).
%\end{equation*}
%%
\end{lemma}

On the basis of Lemma \ref{lemma4.2}, proceeding as in Lemmas 3.18 and 3.19 of \cite{40} and applying standard parabolic regularity theory (see \cite{LSU}), we obtain the following uniform H\"{o}lder estimates for $c_\varepsilon$, $\nabla c_\varepsilon$ and $u_\varepsilon$.

\begin{lemma}\label{lemma4.3}
Let \eqref{1.5}--\eqref{1.6} hold and $m>\frac{3}{2}$. Then there exists $\mu\in (0,1)$ such that
\begin{equation*}
\|c_\varepsilon\|_{C^{\mu,\frac{\mu}{2}}(\bar\Omega\times[t, t+1])}\leq C\quad\text{for~all}~t \in[0,\infty)
\end{equation*}
as well as
\begin{equation*}
\|u_\varepsilon\|_{C^{\mu,\frac{\mu}{2}}(\bar\Omega\times[t, t+1])}\leq C\quad\text{for~all}~t \in [0,\infty)
\end{equation*}
and such that for any $\delta>0$, one can find $C(\delta)>0$ fulfilling
\begin{equation*}
\|\nabla c_\varepsilon\|_{C^{\mu,\frac{\mu}{2}}(\bar\Omega\times[t, t+1])}
\leq C(\delta)
\quad\text{for~all}~t \in[\delta,\infty).
\end{equation*}
\end{lemma}

Let us finally establish regularity properties of the time derivatives of certain powers of $n_\varepsilon+\varepsilon$ by using Lemma \ref{lemma4.2} and the fact that
$$
\frac{m(p-1)}{4}\int^T_0\int_\Omega(n_\varepsilon+\varepsilon)^{m+p-3}|\nabla n_\varepsilon|^2
\le\frac{1}{p}\int_\Omega(n_0+\varepsilon)^p+C_5T\quad{\rm for~all}~T>0
$$
with $p>\max\{1,m-\frac1m\}$ (see \eqref{eq3.5}), whose proofs are quite similar to those of Lemmas 3.22 and 3.23 in \cite{40}.

\begin{lemma} \label{lemma4.4}
Let \eqref{1.5}--\eqref{1.6} hold and $m>\frac{3}{2}$. Then
\begin{equation*}
\|\partial_t n_\varepsilon(\cdot,t)\|_{\left(W_0^{2,2}(\Omega)\right)^*} \leq C \quad \text{for all } t\in(0,\infty).
\end{equation*}
Moreover, for any given $T>0$, there exists $C(T)>0$, independent of $\varepsilon$, such that
\begin{equation*}
\int_{0}^{T} \left\| \partial_t (n_\varepsilon + \varepsilon)^\zeta(\cdot,t) \right\|_{\left(W_0^{2,2}(\Omega)\right)^*} dt \leq C(T),
\end{equation*}
%%
%and
%%
%\begin{equation*}
%\int_{0}^{T}\int_{\Omega} \left|\nabla (n_\varepsilon + \varepsilon)^\zeta\right|^2\leq C(T)
%\end{equation*}
%%
where $\zeta>\max\{m,2(m-1)\}$.
\end{lemma}

\section{Proof of Theorem \ref{th1}}

In this section, we give the proof of Theorem \ref{th1} by passing to the limit in the regularized problem \ref{e9} as $\varepsilon\to0$. We begin by presenting the definition of weak solutions to the system \eqref{e1}.

\begin{Definition}\label{def1}
Assume that $(n_0,c_0,u_0)$ satisfies \eqref{1.6}. Let $0<T<\infty$. A triple of functions $(n,c,u)$ is called a weak solution of the problem \eqref{e1} in $\Omega\times(0,T)$ if
$n\ge0$, $c\ge0$ in $\Omega\times(0,T)$,
\begin{equation*}
n \in L^1_{\text{loc}}(\bar\Omega \times [0,T)),\quad
c \in L^1_{\text{loc}}([0,T); W^{1,1}(\Omega)),\quad
u \in L^1_{\text{loc}}([0,T); W^{1,1}(\Omega)),
\end{equation*}
and
\begin{equation*}
n^m,c|u|, n|u|~{\rm and}~ n|\nabla c|~{\rm belong~ to}~L^1_{\text{loc}}(\bar\Omega \times [0,T))
\end{equation*}
as well as $\nabla\cdot u=0$ in the distributional sense in $\Omega\times(0,T)$. Moreover,
\begin{equation*}
-\int_{0}^{T}\int_{\Omega} n\psi_t - \int_{\Omega} n_0\psi(\cdot,0)
= \int_{0}^{T}\int_{\Omega} n^m \Delta\psi	
+ \int_{0}^{T}\int_{\Omega} n\nabla c \cdot \nabla\psi
-\int_{0}^{T}\int_{\Omega} n\nabla \phi \cdot \nabla\psi
+ \int_{0}^{T}\int_{\Omega} nu \cdot \nabla\psi
\end{equation*}
for any $\psi\in C_0^{\infty}(\bar{\Omega}\times [0,T))$ satisfying $
\nabla\psi\cdot\nu= 0$ on $\partial\Omega \times (0,T)$, and
\begin{equation*}
\begin{aligned}
-\int_{0}^{T}\int_{\Omega} c\psi_t - \int_{\Omega} c_0\psi(\cdot,0)
&= -\int_{0}^{T}\int_{\Omega} \nabla c\cdot\nabla\psi
- \int_{0}^{T}\int_{\Omega} c\psi+ \int_{0}^{T}\int_{\Omega} n\psi+ \int_{0}^{T}\int_{\Omega} cu\cdot\nabla\psi
\end{aligned}
\end{equation*}
for any $\psi \in C_0^{\infty}(\bar{\Omega}\times [0,T))$ as well as
\begin{equation*}
\begin{split}
&-\int_{0}^{T}\int_{\Omega} u\cdot\psi_t - \int_{\Omega} u_0\cdot\psi(\cdot,0)
\\
=& \kappa \int_{0}^{T}\int_{\Omega} u\otimes u \cdot \nabla\psi
- \int_{0}^{T}\int_{\Omega} \nabla u \cdot \nabla\psi
- \int_{0}^{T}\int_{\Omega} n\nabla\phi \cdot \psi
+\int_{0}^{T}\int_{\Omega} n\nabla c \cdot \psi
\end{split}
\end{equation*}
for any $\psi \in C_0^{\infty}(\Omega\times [0,T);\mathbb{R}^2)$ fulfilling $\nabla\cdot\psi\equiv0$ in $\Omega\times(0,T)$.
\end{Definition}

\begin{Definition}
\label{def2}
We call $(n,c,u)$ a global weak solution of \eqref{e1} if $(n,c,u)\colon \Omega\times(0,\infty)\to \mathbb{R}^4$ is a weak solution of \eqref{e1} in $\Omega\times(0,T)$ for any $0<T<\infty$.
\end{Definition}

Now we are ready to prove Theorem \ref{th1}.

\begin{proof}[Proof of Theorem \ref{th1}]
In view of Lemmas \ref{lemma4.2}--\ref{lemma4.4}, by means of the Arzel\`a-Ascoli theorem, the Aubin-Lions lemma \cite{Te-77} and Egorov's theorem, and proceeding as in \cite{32,40}, one can find a sequence $\{\varepsilon_j\}_{j\in\mathbb{N}} \subset (0,1)$ and a triple of bounded functions $(n,c,u)$ belonging to the spaces indicated in Definition \ref{def1} such that $\varepsilon_j \searrow0$ as $j\to\infty$, $n\ge 0$, $c\ge 0$ in $\Omega\times(0,\infty)$, and the following convergences hold as $j\to\infty$:
\begin{equation} \label{5.1}
\begin{cases}
n_{\varepsilon_j} \to n \quad\text{a.e. in } \Omega \times (0,\infty),
\\
n_{\varepsilon_j} \overset{*}{\rightharpoonup} n \quad\text{in } L^\infty(\Omega \times (0,\infty)),
\\
n_{\varepsilon_j} \to n\quad \text{in } C^0_{\text{loc}}\left([0,\infty);\left(W_0^{2,2}(\Omega)\right)^*\right),
\\

c_{\varepsilon_j} \to c\quad \text{in } C^0_{\text{loc}}(\bar{\Omega} \times [0,\infty)),
\\
\nabla c_{\varepsilon_j} \to \nabla c\quad \text{in } C^0_{\text{loc}}(\bar{\Omega} \times (0,\infty)),
\\
\nabla c_{\varepsilon_j} \overset{*}{\rightharpoonup} \nabla c\quad \text{in } L^\infty(\Omega \times (0,\infty)),
\\
u_{\varepsilon_j} \to u\quad \text{in } C^0_{\text{loc}}(\bar{\Omega} \times [0,\infty)),
\\
u_{\varepsilon_j} \overset{*}{\rightharpoonup}  u\quad \text{in } L^\infty((0,\infty);W^{1,p}(\Omega)) \quad{\rm for}~ 1<p<\frac1{1-\gamma}.
\end{cases}
\end{equation}

Using the convergence properties in \eqref{5.1} and the standard arguments, we can pass to the limit $\varepsilon_j \searrow 0$ in the corresponding weak formulations of solutions of the regularized problems \eqref{e9}. This guarantees the existence of a pressure function $P$ such that $(n,c,u,P)$ is a weak solution to \eqref{e1}. The proof is complete.
\end{proof}

\section*{Acknowledgment}

This work was partly supported by the National Natural Science Foundation of China
(No. 12561035, 12261047), and Jiangxi Provincial Natural Science Foundation (No. 20262BAC220023, 20243BCE51015).

\end{document}